\documentclass{amsart}
\usepackage{amsmath,amssymb,amsthm,mathtools,mathrsfs,booktabs,graphicx}
\usepackage[colorlinks=true,linkcolor=blue,citecolor=blue,urlcolor=blue]{hyperref}
\hypersetup{pdftitle={Root dynamics of entire functions under fractional integration},
  pdfauthor={Patrick Lawless}}
\theoremstyle{plain}
\newtheorem{theorem}{Theorem}[section]
\newtheorem{lemma}[theorem]{Lemma}
\newtheorem{corollary}[theorem]{Corollary}
\newtheorem{proposition}[theorem]{Proposition}
\newtheorem{conjecture}[theorem]{Conjecture}
\theoremstyle{definition}
\newtheorem{definition}[theorem]{Definition}
\newtheorem{example}[theorem]{Example}
\theoremstyle{remark}
\newtheorem{remark}[theorem]{Remark}
\numberwithin{equation}{section}

\newcommand{\LF}{\mathcal L[F]}
\newcommand{\C}{\mathbb C}
\newcommand{\R}{\mathbb R}
\newcommand{\Z}{\mathbb Z}
\newcommand{\dd}{\mathcal D}
\renewcommand{\Re}{\operatorname{Re}}
\renewcommand{\Im}{\operatorname{Im}}
\DeclareMathOperator{\Res}{Res}
\DeclareMathOperator{\erfc}{erfc}
\DeclareMathOperator{\Var}{Var}
\DeclareMathOperator{\He}{He}
\DeclareMathOperator{\Log}{Log}

\begin{document}

\title[Entire functions under fractional integration]{Root dynamics of entire functions
under fractional integration}

\author{Patrick Lawless}
\address{Independent researcher}
\email{plawless@alumni.nd.edu}
\date{December 17, 2026}


\begin{abstract}
Repeated integration of a polynomial from the origin moves its zeros along asymptotic lines, and
after division by the order they converge to the zeros of a factorially weighted transform. We
extend that theory to entire functions and real orders. After removing the
power at the origin and rescaling the variable, the Riemann--Liouville integrals converge
locally uniformly to the Laplace transform on a domain determined by growth. Each
simple zero of the transform determines a unique nearby zero of the rescaled integrals, with an asymptotic expansion
determined by the transform, and near a nonzero multiple zero the leading displacements follow a
Hermite polynomial. Unlike in the polynomial case, the rescaled integrals, viewed as functions of
the order, have poles at the negative integers, which accumulate at infinity. For exponential polynomials under
explicit hypotheses, the expansion of such a zero is Gevrey-1 and Borel summable. For exponential sums its
Borel transform continues analytically off an explicit discrete set, and a large-order law with a
Stokes factor is conjectured and tested. For every finite exponential sum we determine
all finite limit points of the scaled zeros. This set consists of ties between dominant
contributions and of zeros of the rational continuation of the transform where that continuation
alone dominates. We derive spacing and counting laws near regular two-term ties, recovering
Szeg\H{o}'s theorem for the exponential series. For $e^{-x^2}$ the scaled zeros
accumulate exactly on the diagonals $y=t(1\pm i)$, $t\in\mathbb R$. For real entire functions of exponential type
bounded on the real line, strip hypotheses give an eventual count of the nonzero real zeros
with multiplicity, and every finite conjugation-symmetric multiset of nonzero limiting zeros is
realized by a trigonometric polynomial in a prescribed strip.
\end{abstract}

\maketitle

\section{Introduction}\label{sec:intro}

\enlargethispage{4pt}Let $P$ be a polynomial and $J^\alpha$ the Riemann--Liouville integral of order $\alpha$ from
the origin. Borwein, Chen, and Dilcher \cite{BCD} showed that after division by $n$ the nonzero
zeros of the $n$-fold integral $J^nP$ converge to the zeros of the factorially weighted transform
$\sum_ja_jj!\,y^j$. In \cite{ARD}, we treated integer and fractional orders in a single rational
family, obtained convergent expansions of every branch of zeros about a simple zero of the
transform, and described collisions and multiple zeros. This paper asks what
becomes of that theory when the polynomial is replaced by an entire function.

The answer has three parts. First (Sections~\ref{sec:setting}--\ref{sec:branch}), the family $Q_\alpha[F]$ of rescaled
Riemann--Liouville integrals (Definition~\ref{def:Q}) remains well defined, and its limit is the Laplace transform
$\LF(y)=\int_0^\infty e^{-v}F(yv)\,dv$, the average of $F(yT)$ over an exponential variable $T$,
which converges on an open set $\Omega_F$ determined by
the growth of $F$. On $\Omega_F$ the branch theorem of \cite{ARD} survives with the same
coefficients, now written in terms of $\LF$ alone (Theorem~\ref{thm:branch}), and a multiple zero
splits on the square-root scale according to a Hermite polynomial
(Proposition~\ref{prop:hermite}). For real $F$ bounded by
$Ae^{\tau|\Im z|}$, under the boundary and lower-bound hypotheses of Theorem~\ref{thm:real}, the
nonzero real zeros eventually correspond, with multiplicity, to the nonzero
real zeros of $\LF$ (Theorem~\ref{thm:real} and Corollary~\ref{cor:realmult}). Every finite
conjugation-symmetric configuration of nonzero limiting zeros is realized by a trigonometric
polynomial (Theorem~\ref{thm:count}).

Second (Section~\ref{sec:borel}), the analyticity in $h=1/\alpha$ that made the expansions of
\cite{ARD} convergent is lost. As a function of $h$, the family $Q_{1/h}[F]$ has at most simple poles at $h=-1/\ell$, generically
nonremovable for every $\ell$ when $F$ is transcendental (Proposition~\ref{prop:poles}). These poles
do not by themselves decide whether an individual zero branch converges. For
exponential polynomials we write the family as a convergent sum over these poles and compute its
Borel transform in closed form with Lambert's function. Under explicit hypotheses on the exponents
and on the limiting zero, a branch expansion is Gevrey-1 and Borel summable
(Theorem~\ref{thm:summable}), and its Borel transform continues analytically off an explicit
discrete set of allowed singularities (Theorem~\ref{thm:resurgent}). A large-order law with an
explicit Stokes factor is derived formally and tested in exact arithmetic
(Conjecture~\ref{conj:largeorder}). If it holds, the expansion for $e^x-2$ diverges.

Third (Sections~\ref{sec:szego}--\ref{sec:general}), we describe the finite accumulation points
of the scaled zeros outside $\Omega_F$. For every finite exponential sum
$F=\sum_kb_ke^{\mu_kx}$ with constant coefficients we determine the full limit set
(Theorem~\ref{thm:limitset}). Each exponential is present only on a half-plane, where its size
is governed by Szeg\H{o}'s function, and the zeros accumulate exactly where two dominant terms tie
and at the zeros of the rational continuation of $\LF$ where it alone dominates. Near a regular
two-term tie the zeros have an explicit local spacing and an explicit counting law
(Proposition~\ref{prop:ties}). For $F=e^x$ this is Szeg\H{o}'s theorem on the remainders of the
exponential series \cite{Szego}. For the Gaussian $e^{-x^2}$, of order two, the scaled zeros
accumulate exactly on the lines $\Re y^2=0$ (Proposition~\ref{prop:gauss}).

\emph{Related work.} Zero-free regions for iterates of fractional integrals and other
multiplier-sequence operators were studied by Prather and Shaw \cite{PratherShaw}. Bleher and
Mallison \cite{BleherMallison} determined the scaled zero attractors of the Taylor sections of
exponential sums, extending Szeg\H{o}'s results for $e^z$, $\sin z$, and $\cos z$. For $F=e^x$ and
integer orders our family consists of Taylor remainders, but for general $F$ and real orders it is
a different object, and our limit sets are governed by the Laplace transform rather than by the
sections. The incomplete gamma function behind Sections~\ref{sec:borel}--\ref{sec:oneexp} has a
detailed resurgence theory, with late coefficients, error bounds, and exponentially improved
expansions, due to Olde Daalhuis \cite{OldeDaalhuis} and Nemes \cite{NemesI,NemesII}, and its
transition regions are treated in \cite{NemesOD,Nemes}. We use that structure as an input and
study the implicitly defined zero branches. Implicitly defined Borel summable series are treated by
Nikolaev \cite{Nikolaev}, and Sauzin \cite{Sauzin} and Kamimoto and Sauzin \cite{KamimotoSauzin}
develop the resurgent framework we use.

Numerical and exact computations appear as examples and remarks. They are labeled as such and
are not used in any proof. Section~\ref{sec:open} lists open problems.

\section{Setting}\label{sec:setting}

Let $F(x)=\sum_{j\ge0}a_jx^j$ be entire. For $\alpha>0$ the Riemann--Liouville integral is
\[
J^\alpha F(x)=\frac1{\Gamma(\alpha)}\int_0^x(x-t)^{\alpha-1}F(t)\,dt
=\sum_{j\ge0}a_j\frac{j!}{\Gamma(j+\alpha+1)}\,x^{j+\alpha},
\]
where for complex $x$ the integral is taken along the segment from $0$ to $x$, so that with $t=xu$
the integral equals $x^\alpha\Gamma(\alpha)^{-1}\int_0^1(1-u)^{\alpha-1}F(xu)\,du$. Hence $J^\alpha F(x)=x^\alpha
G_\alpha(x)$, where $G_\alpha$ is entire and the power $x^\alpha$ carries the only branching; all
statements about zeros refer to $G_\alpha$. As in \cite{ARD}, set $h=1/\alpha$
and
\begin{equation}\label{eq:cj}
c_j(h)=\prod_{\ell=1}^j(1+\ell h)^{-1}=\frac{\Gamma(1+\alpha)\,\alpha^j}{\Gamma(1+\alpha+j)}.
\end{equation}

\begin{definition}\label{def:Q}
For entire $F$ and $\alpha>0$,
\begin{equation}\label{eq:Q}
Q_\alpha[F](y)=\Gamma(\alpha+1)(\alpha y)^{-\alpha}J^\alpha F(\alpha y)
=\sum_{j\ge0}a_j\,j!\,c_j(1/\alpha)\,y^j .
\end{equation}
\end{definition}

Since $Q_\alpha[F](y)=\Gamma(\alpha+1)G_\alpha(\alpha y)$, the zeros of $G_\alpha$ are $\alpha$
times the zeros of $Q_\alpha[F]$; as in \cite{ARD}, we call them the zeros of $J^\alpha F$. For
integer $n$ one has $J^nF(x)=x^nQ_n[F](x/n)/n!$ on all of $\C$. For a polynomial, \eqref{eq:Q} is
the scaled family of \cite{ARD}, whose limit transform goes back to \cite{BCD}. The substitution
$t=xu$ in the integral gives the representation used throughout:
\begin{equation}\label{eq:beta}
Q_\alpha[F](y)=\alpha\int_0^1(1-u)^{\alpha-1}F(\alpha yu)\,du
=\int_0^\alpha f_\alpha(v)\,F(yv)\,dv=\mathbb E\bigl[F(yT_\alpha)\bigr],
\end{equation}
where $f_\alpha(v)=(1-v/\alpha)^{\alpha-1}$ on $[0,\alpha]$ is the density of $T_\alpha=\alpha
U_\alpha$ with $U_\alpha\sim\mathrm{Beta}(1,\alpha)$, and
$\mathbb E[T_\alpha^j]=j!\,c_j(1/\alpha)$.

\begin{proposition}\label{prop:entire}
For every entire $F$ and $\alpha>0$, $Q_\alpha[F]$ is entire, and
\[
\max_{|y|=r}|Q_\alpha[F](y)|\le\max_{|x|=\alpha r}|F(x)|.
\]
In particular the order of $Q_\alpha[F]$ is at most that of $F$, and if $F$ has exponential type
$\tau$, then $Q_\alpha[F]$ has type at most $\alpha\tau$.
\end{proposition}

\begin{proof}
Since $0\le T_\alpha\le\alpha$, \eqref{eq:beta} is an average of values of $F$ on the segment
$[0,\alpha y]$, and the bound follows from the maximum principle. Entirety follows from the
coefficient bound $|a_j\,j!\,c_j|=|a_j|\,\mathbb E[T_\alpha^j]\le|a_j|\alpha^j$.
\end{proof}

\section{The integration order: poles and loss of analyticity}\label{sec:poles}

In \cite[Lemma~4.1]{ARD}, analyticity of the family in $h$ on $|h|<1/m$ is what makes the branch
expansion convergent. That disk shrinks to a point as the degree $m$ grows, and the next result
says exactly what replaces it.

\begin{proposition}\label{prop:poles}
For fixed $y$, $\alpha\mapsto Q_\alpha[F](y)$ extends meromorphically to $\C$, with at most simple
poles at $\alpha=-\ell$, $\ell=1,2,\dots$, and
\begin{equation}\label{eq:residue}
\Res_{\alpha=-\ell}Q_\alpha[F](y)=-\frac{\ell^\ell y^\ell}{(\ell-1)!}\,F^{(\ell)}(-\ell y).
\end{equation}
\end{proposition}

\begin{proof}
Write the $j$th term of \eqref{eq:Q} as $a_j\,j!\,\alpha^jy^j/\bigl((\alpha+1)(\alpha+2)\cdots
(\alpha+j)\bigr)$. On a compact set of $\alpha$ avoiding the negative integers, the denominator
is at least a constant times $(j-k)!$ for a fixed $k$, so the series converges uniformly because
$F$ is entire. On a small disk about $-\ell$, multiply by $\alpha+\ell$ before summing; the
remaining denominator admits the same factorial bound, so the sum is holomorphic there. Only the
terms with $j\ge\ell$ have a pole at $-\ell$; each such pole is simple, with residue
$a_j\,j!\,(-\ell y)^j/\bigl((-1)^{\ell-1}(\ell-1)!\,(j-\ell)!\bigr)$. Summing over $j\ge\ell$,
\[
\frac{(-1)^{\ell-1}}{(\ell-1)!}\sum_{j\ge\ell}a_j\frac{j!}{(j-\ell)!}(-\ell y)^j
=\frac{(-1)^{\ell-1}(-\ell y)^\ell}{(\ell-1)!}F^{(\ell)}(-\ell y),
\]
which is \eqref{eq:residue}.
\end{proof}

\begin{corollary}\label{cor:poles}
If $F$ is a polynomial of degree $m$, the poles are confined to $\ell\le m$, and in $h$ they lie
at $-1/\ell$, recovering \cite[Lemma~4.1]{ARD}. If $F$ is not a polynomial, then for every
$y\ne0$ outside a countable set all the residues \eqref{eq:residue} are nonzero. For such $y$ the
poles $h=-1/\ell$ of $h\mapsto Q_{1/h}[F](y)$ accumulate at $h=0$, and $Q$ is not analytic at
$h=0$.
\end{corollary}

\begin{proof}
For transcendental $F$ no derivative $F^{(\ell)}$ vanishes identically, so for each $\ell$ the
zeros of $y\mapsto y^\ell F^{(\ell)}(-\ell y)$ form a countable set. Take the union over $\ell$.
\end{proof}

The poles prevent the analytic-family argument of \cite{ARD}. They do not decide convergence of
an individual zero branch. Accordingly, the expansions of Section~\ref{sec:branch} are proved to be
asymptotic, Section~\ref{sec:borel} proves Gevrey-1 bounds and Borel summability under explicit
hypotheses, and divergence is supported there by a conjectured large-order law and exact
computation. Some branches converge; if $F(0)=0$, the zero $\lambda=0$ of $\LF$ gives the trivial
branch $y\equiv0$. The poles lie on the negative $h$-axis, where the Borel singularities of
Section~\ref{sec:borel} also lie.

\section{The limit: a Laplace transform on a growth domain}\label{sec:laplace}

As $\alpha\to\infty$, $f_\alpha(v)\to e^{-v}$ for every $v\ge0$, so $T_\alpha$ converges in law to
an exponential variable $T$ with $\mathbb E[T^j]=j!$. The natural limit of \eqref{eq:beta} is
therefore
\begin{equation}\label{eq:laplace}
\LF(y)=\mathbb E[F(yT)]=\int_0^\infty e^{-v}F(yv)\,dv.
\end{equation}

\begin{definition}\label{def:Omega}
$\Omega_F$ is the set of $y\in\C$ that have a neighborhood $N$ and an $\varepsilon>0$ with
$\sup_{y'\in N}\int_0^\infty e^{-(1-\varepsilon)v}|F(y'v)|\,dv<\infty$.
\end{definition}

$\Omega_F$ is open, and $\LF$ is holomorphic on it. Indeed, with $N$ and $\varepsilon$ as in the
definition, $\int_V^\infty e^{-v}|F(y'v)|\,dv\le Ce^{-\varepsilon V}$ for $y'\in N$, so the
integrals over $[0,V]$, which are entire in $y$, converge uniformly on $N$. Cauchy's formula then
justifies differentiation under the integral, and the same holds with polynomial weights in $v$
after replacing $\varepsilon$ by $\varepsilon/2$. If $F$
has exponential type $\tau$, then $\{|y|<1/\tau\}\subset\Omega_F$, and there termwise integration
gives $\LF(y)=\sum_ja_j\,j!\,y^j$, the transform of \cite{BCD,ARD}. For a polynomial
$\Omega_F=\C$.

\begin{proposition}\label{prop:Omega}
\begin{enumerate}
\item Let $F$ have exponential type $\tau$ and indicator $h_F$. Then
$\Omega_F\supseteq\{y:|y|\,h_F(\arg y)<1\}$, and on $\{|y|<1/\tau\}$, $\LF(y)=y^{-1}B_F(1/y)$,
where $B_F(w)=\sum_ja_j\,j!\,w^{-j-1}$ is the Borel transform of $F$. Hence $\LF$ continues
analytically to every $y\ne0$ with $1/y$ outside the conjugate indicator diagram of $F$.
\item For an exponential sum $F=\sum_kb_ke^{\mu_kx}$ with constant coefficients, distinct $\mu_k$, and all
$b_k\ne0$, $\LF(y)=\sum_kb_k/(1-\mu_ky)$ is rational, and
$\Omega_F=\bigcap_{\mu_k\ne0}\{\Re(\mu_ky)<1\}$.
\item If $F$ has order greater than $1$, or order $1$ and infinite type, then $0\notin\Omega_F$,
and $\Omega_F$ can be empty. For example, $F=e^{-x^2}$ gives
$\Omega_F=\{|\arg y|<\pi/4\}\cup\{|\arg(-y)|<\pi/4\}$, and $F=\cosh(x^2)$ gives $\Omega_F=\emptyset$.
\end{enumerate}
\end{proposition}

The representation in (1) is classical; see \cite[Ch.~5]{Boas}.

\begin{proof}
(1) For every $\varepsilon>0$ one has $|F(re^{i\vartheta})|\le A_\varepsilon
e^{(h_F(\vartheta)+\varepsilon)r}$ uniformly in $\vartheta$, and $h_F$ is continuous
\cite[Ch.~5]{Boas}. This bound gives the inclusion. The Borel relation is termwise, and the
continuation statement is P\'olya's representation \cite[Ch.~5]{Boas}.

(2) The formula is termwise from $\int_0^\infty e^{-v}e^{\mu yv}\,dv=1/(1-\mu y)$, and it gives
$\supseteq$. Conversely, suppose $\Re(\mu_ky)\ge1$ for some $k$, and let $M\ge1$ be the largest
value of $\Re(\mu_ky)$. The terms attaining it contribute $e^{Mv}$ times a nonzero trigonometric
sum $T(v)$, and the remaining terms are smaller by an exponential factor. The mean of $|T|^2$ over
long intervals is positive, and $|T|^2\le\|T\|_\infty|T|$, so $|T|$ also has a positive lower mean.
So the integral diverges at $y$, and $y\notin\Omega_F$.

(3) If $0\in\Omega_F$, differentiating \eqref{eq:laplace} under the integral at $y=0$ shows that
$\LF$ is holomorphic near $0$ with Taylor coefficients $a_j\,j!$, so
$\limsup(j!\,|a_j|)^{1/j}<\infty$, which says that $F$ has exponential type
\cite[Ch.~2]{Boas}. For $F=e^{-x^2}$ the integrand is $e^{-v-y^2v^2}$. Its integrability is
uniform on a neighborhood of $y$ exactly when $\Re y^2>0$; on the rays $\Re y^2=0$ it is
integrable, but points arbitrarily close by have $\Re y^2<0$. For $\cosh(x^2)$ every
neighborhood contains points with $\Re y^2\ne0$, where $|F(yv)|$ grows like $e^{|\Re y^2|v^2}$.
\end{proof}

We call $\sum_kb_ke^{\mu_kx}$ with constant $b_k$ an \emph{exponential sum}, and
$\sum_kP_k(x)e^{\mu_kx}$ with polynomial $P_k$ an \emph{exponential polynomial}; the limit-set
results of Sections~\ref{sec:szego}--\ref{sec:general} are stated for exponential sums.

For $F=e^{-x^2}$ the transform can be computed on all of $\Omega_F$: with $s$ the square root of
$y^2$ having $\Re s>0$,
$\LF(y)=\frac{\sqrt\pi}{2s}\,e^{1/(4s^2)}\erfc\bigl(\frac1{2s}\bigr)$. Since $\erfc$ has no zeros in
the closed right half-plane \cite[\S7.13]{DLMF}, $\LF$ is zero-free on $\Omega_F$, and by
Corollary~\ref{cor:hurwitz} below every compact subset of $\Omega_F$ is eventually free of zeros
of $Q_\alpha[F]$.

\begin{theorem}\label{thm:conv}
$Q_\alpha[F]\to\LF$ locally uniformly on $\Omega_F$ as $\alpha\to\infty$. More precisely, if
$S\subset\C$ and there are $A,\delta>0$ with $|F(yv)|\le Ae^{(1-\delta)v}$ for all $y\in S$ and
$v\ge0$, then the convergence is uniform on $S$.
\end{theorem}

\begin{proof}
Since $\log(1-t)\le-t$, $f_\alpha(v)\le e^{-(1-1/\alpha)v}$ for $\alpha\ge1$, and
$e^vf_\alpha(v)\to1$ uniformly on bounded $v$-intervals. Fix $\varepsilon>0$ and put
$g_\alpha(v)=|e^{(1-\varepsilon)v}f_\alpha(v)-e^{-\varepsilon v}|$, with $f_\alpha=0$ for
$v>\alpha$. Then $g_\alpha\le2e^{-(\varepsilon/2)v}$ for $\alpha\ge2/\varepsilon$, and
$g_\alpha\to0$ uniformly on $[0,V]$ for each $V$. Hence $\sup_{v\ge0}g_\alpha(v)\to0$. By
\eqref{eq:beta},
\[
|Q_\alpha[F](y)-\LF(y)|\le\sup_vg_\alpha(v)\int_0^\infty e^{-(1-\varepsilon)v}|F(yv)|\,dv,
\]
and the integral is bounded on compact subsets of $\Omega_F$ for a suitable $\varepsilon$. Under
the hypothesis on $S$, take $\varepsilon=\delta/2$; then the integral is at most $2A/\delta$ for
every $y\in S$.
\end{proof}

\begin{corollary}\label{cor:hurwitz}
Let $F\not\equiv0$. As $\alpha\to\infty$, the zeros of
$Q_\alpha[F]$ in $\Omega_F$ converge to the zeros of $\LF$, with multiplicity. Every other limit
point of the scaled zeros $y=x/\alpha$ of $J^\alpha F$ lies in $\C\setminus\Omega_F$ or at
$\infty$.
\end{corollary}

\begin{proof}
First, $\LF\not\equiv0$ on each component of $\Omega_F$. If $\LF$ vanished near some $y_0\ne0$,
then for real $t$ near $1$ we would have $0=\LF(ty_0)=t^{-1}\int_0^\infty e^{-u/t}F(y_0u)\,du$, so
the Laplace transform of $u\mapsto F(y_0u)$ would vanish on an interval; by uniqueness and
analyticity $F=0$. Every component of $\Omega_F$ is open, so it contains such a $y_0$. The
statement is then Hurwitz's theorem applied with Theorem~\ref{thm:conv}, on compact subsets of
$\Omega_F$.
\end{proof}

For a polynomial, $\Omega_F=\C$ and the corollary is the convergence theorem of \cite{BCD}. For
transcendental $F$ there are in general infinitely many zeros, but only as many limit points in
$\Omega_F$ as $\LF$ has zeros there. The others have their limit points outside $\Omega_F$, and
Sections~\ref{sec:szego}--\ref{sec:general} describe where they go.

\subsection{Real zeros}\label{subsec:real}

\begin{theorem}\label{thm:real}
Let $F$ be real entire with $|F(z)|\le Ae^{\tau|\Im z|}$ for some $\tau>0$, let $0<\delta<1$, and
let $S=\{|\Im y|\le(1-\delta)/\tau\}$. Suppose that $\LF$ has no zeros on $\partial S$ and that
$\liminf|\LF(y)|>0$ as $|y|\to\infty$ in $S$. Then $\LF$ has finitely many zeros in $S$. Choose
$\rho_0>0$ so that the closed disks of radius $\rho_0$ about the distinct zeros of $\LF$ in $S$ are
pairwise disjoint and lie in the interior of $S$, those about nonreal zeros miss the real axis, and
those about nonzero zeros omit $0$. For each $0<\rho\le\rho_0$ and all sufficiently large real
$\alpha$ the following hold. Every zero of $G_\alpha$ in $\alpha S=\{|\Im x|\le(1-\delta)\alpha/\tau\}$
other than $x=0$ lies in a disk $|x-\alpha\lambda|<\alpha\rho$ about $\alpha\lambda$ for some nonzero
zero $\lambda$ of $\LF$ in $S$, and that disk contains exactly as many zeros of $G_\alpha$, counted
with multiplicity, as the multiplicity of $\lambda$.
If $\lambda$ is real and simple, the corresponding zero is real. In particular, if the nonzero real
zeros of $\LF$ are simple, the number of nonzero real zeros of $G_\alpha$ equals the number of
nonzero real zeros of $\LF$; for multiple real zeros see Corollary~\ref{cor:realmult}.
\end{theorem}

\begin{proof}
For $y\in S$, $|F(yv)|\le Ae^{(1-\delta)v}$, so Theorem~\ref{thm:conv} gives uniform convergence
on $S$. Since $S\subset\{|\Im y|<1/\tau\}\subset\Omega_F$ and $\LF$ stays away from zero near
infinity in $S$, its zeros in $S$ are finitely many, and $|\LF|\ge\eta>0$ on $S$ outside the disks
of radius $\rho\le\rho_0$ about them. Once $\sup_S|Q_\alpha[F]-\LF|<\eta$, Rouch\'e's theorem
gives in each disk as many zeros of $Q_\alpha[F]$ as the multiplicity of the center, and none
elsewhere in $S$. Since $F$ is real, the zeros of $Q_\alpha[F]$ are symmetric under conjugation, so
a single zero in a disk about a real $\lambda$ is real. Finally, $Q_\alpha[F](y)=\Gamma(\alpha+1)
G_\alpha(\alpha y)$, and a zero of $\LF$ at $0$ (of the same order as that of $F$ at $0$, since
the coefficient multiplier is diagonal) corresponds to the excluded zero at $x=0$.
\end{proof}

The growth hypothesis cannot be dropped. For the real entire function $F(x)=e^x\sin x$, of
exponential type but unbounded on $\R$, $\LF(y)=y/(1-2y+2y^2)$ has no nonzero real zero, yet for
every integer $n\ge1$,
$J^nF(x)=\Im\bigl[(1+i)^{-n}\bigl(e^{(1+i)x}-\sum_{j<n}((1+i)x)^j/j!\bigr)\bigr]
=2^{-n/2}e^x\sin(x-n\pi/4)+O(x^{n-1})$ as $x\to+\infty$, so $J^nF$ has infinitely many positive
zeros.

\begin{example}\label{ex:cos}
Let $F=\cos x-c$, so $\tau=1$ and $\LF(y)=(1+y^2)^{-1}-c$. For $0<c<1$, $\LF$ has the simple real
zeros $\pm\lambda$, $\lambda=\sqrt{1/c-1}$, no other zeros, and $\LF\to-c$ at infinity. So
although $\cos x-c$ has infinitely many real zeros, $J^n(\cos x-c)$ has, for all large $n$,
exactly two nonzero real zeros. By Theorem~\ref{thm:branch} below they are
$\pm\bigl(n\lambda+C+O(1/n)\bigr)$ with $C=\lambda(2c-\tfrac12)$; for $c=\tfrac12$ this is
$\pm\bigl(n+\tfrac12+\tfrac3{8n}+O(n^{-2})\bigr)$. For $c<0$, $\LF>0$ on $\R$, and
$J^n(\cos x-c)$ eventually has no nonzero real zeros at all. Numerically, in the scanned range
$0<x<6n$, there is exactly one positive real zero at $n=6,12,24,40$ for $c=\frac12$ and none for
$c=-\frac12$ at $n=12,40$; at $n=40$ the zero for $c=\frac14$ lies within the scan step $0.05$
of $n\sqrt3$, consistent with $C=0$.
\end{example}

The mechanism is the opposite of preserving real-rootedness. Real zeros of $F$ are not carried
along; only the zeros of $\LF$ survive. Indeed the family does not preserve real-rootedness even
for quadratics: by \eqref{eq:beta},
$Q_\alpha[(1+x)^2](y)=1+2y\,\mathbb E[T_\alpha]+y^2\,\mathbb E[T_\alpha^2]$ has discriminant
$-4\Var(T_\alpha)<0$ for every $\alpha>0$. Rotating $y$ shows that it preserves no line through the
origin either.

Which configurations of limiting zeros can occur? Every finite one that is compatible with
conjugation symmetry.

\begin{theorem}\label{thm:count}
Let $Z$ be a finite multiset in $\C\setminus\{0\}$, invariant under complex conjugation, of total
multiplicity $M$, and let $H>\max_{\lambda\in Z}|\Im\lambda|$ ($H>0$ arbitrary if $Z=\emptyset$).
There is a real trigonometric polynomial
\[
F(x)=b_0+\sum_{k=1}^K\bigl(c_k\cos\tau_kx+d_k\sin\tau_kx\bigr),\qquad b_0\ne0,\quad
\tau_1,\dots,\tau_K<1/H,
\]
such that the zeros of $\LF$ in $\{|\Im y|\le H\}$ are exactly the elements of $Z$, with their
multiplicities, together with a simple zero at $0$ when $M$ is odd. Consequently, for all
sufficiently large real $\alpha$, the zeros of $G_\alpha$ in $\{|\Im x|\le\alpha H\}$ other than
$x=0$ lie near the points $\alpha\lambda$, $\lambda\in Z$, as many near each as its multiplicity,
and the number of nonzero real zeros of $G_\alpha$ equals the number of real elements of $Z$,
counted with multiplicity. A simple real $\lambda$ gives a zero at $\alpha\lambda+C_\lambda+O(1/\alpha)$,
with $C_\lambda$ as in Theorem~\ref{thm:branch}.
\end{theorem}

\begin{proof}
If $M=0$, take $F\equiv1$. Otherwise put $P(y)=\prod_{\lambda\in Z}(y-\lambda)$, with
multiplicities, if $M$ is even, and $P(y)=y\prod_{\lambda\in Z}(y-\lambda)$ if $M$ is odd; $P$ has
real coefficients and even degree $2K$. Choose distinct $\tau_1,\dots,\tau_K\in(0,1/H)$, which may
be taken to be rational multiples of one number so that $F$ is periodic, and set
\[
L(y)=\frac{P(y)}{\prod_k(1+\tau_k^2y^2)}
=b_0+\sum_k\Bigl(\frac{\beta_k}{1-i\tau_ky}+\frac{\bar\beta_k}{1+i\tau_ky}\Bigr),
\qquad b_0=\prod_k\tau_k^{-2}\ne0.
\]
The partial fractions have this form because the poles $\pm i/\tau_k$ are simple and $L$ is real
on $\R$. Since $\int_0^\infty e^{-v}e^{\pm i\tau yv}\,dv=(1\mp i\tau y)^{-1}$, $L=\LF$ for
$F=b_0+\sum_k(\beta_ke^{i\tau_kx}+\bar\beta_ke^{-i\tau_kx})$, a real trigonometric polynomial.

With $\tau=\max_k\tau_k$ and $\delta=1-\tau H>0$, $F$ satisfies $|F(z)|\le Ae^{\tau|\Im z|}$, and
$S=\{|\Im y|\le(1-\delta)/\tau\}=\{|\Im y|\le H\}$. The poles $\pm i/\tau_k$ have $|\Im y|>H$, so in
$S$ the zeros of $\LF$ are those of $P$, none on $\partial S$, and $\LF\to b_0\ne0$ at infinity.
Theorem~\ref{thm:real} gives the clusters, and Corollary~\ref{cor:realmult} the real zeros of
multiple real elements of $Z$. When $M$ is odd, the zero of $P$ at $0$ corresponds to the
excluded zero $x=0$, since $F(0)=\LF(0)=P(0)=0$. The location of a simple zero is
Theorem~\ref{thm:branch}.
\end{proof}

\begin{remark}[Parity]\label{rem:parity}
For a trigonometric polynomial with constant term $b_0\ne0$, $\LF(y)\to b_0$ as $y\to\pm\infty$
along $\R$, so $\LF$ has an even number of real zeros counted with multiplicity, and an odd count
needs a zero at the origin, as in the proof. The condition $b_0\ne0$ is needed: $F=\sin x$ has
$\LF=y/(1+y^2)$, with a single real zero. For more general $F$ there is no parity constraint. For instance, the sine integral
$\mathrm{Si}$ satisfies $|\mathrm{Si}(z)|\le A_\varepsilon e^{(1+\varepsilon)|\Im z|}$ and
$\mathcal L[\mathrm{Si}](y)=\arctan y$, so for $0<|c|<\pi/2$, $J^n(\mathrm{Si}-c)$ has exactly one
nonzero real zero for all large $n$, near $n\tan c$.

The same argument settles a prescribed order $r\ge0$ at the origin. Within real trigonometric
polynomials with $b_0\ne0$, the zeros $Z$ together with a zero of order $r$ at $0$ are realizable
exactly when $r+M$ is even: necessity is the parity argument above, and sufficiency is the proof of
Theorem~\ref{thm:count} with $P(y)=y^r\prod_{\lambda\in Z}(y-\lambda)$. Without a growth
restriction every locally finite multiset in $\C$ occurs. If $G=\sum_jb_jy^j$ is entire with the
prescribed zeros, then $F=\sum_jb_jx^j/j!$ has exponential type $0$, so $\Omega_F=\C$ and $\LF=G$,
and Corollary~\ref{cor:hurwitz} applies. In the strip setting of Theorem~\ref{thm:real}, the lower
bound at infinity forces a finite zero set.
\end{remark}

\begin{example}\label{ex:count}
For $Z=\{1,2,-\frac32\}$ and $(\tau_1,\tau_2)=(\frac12,\frac25)$, the sign changes of $Q_n[F]$ on
$[-8,8]$ at $n=40$ and $n=80$ occur near $-1.5$, $0$, $1$, and $2$, where $0$ is the excluded zero.
For $Z=\{1,1,2+i,2-i\}$ and $(\tau_1,\tau_2)=(\frac14,\frac12)$,
\begin{gather*}
F(x)=64-\tfrac{37}3\cos\tfrac x4-\tfrac{328}3\sin\tfrac x4-\tfrac{140}3\cos\tfrac x2
+\tfrac{80}3\sin\tfrac x2,\\
\LF(y)=\frac{(y-1)^2\bigl((y-2)^2+1\bigr)}{(1+y^2/16)(1+y^2/4)},
\end{gather*}
and by Corollary~\ref{cor:realmult} the two zeros near $\alpha$ are real and lie at
$\alpha\pm\sqrt\alpha+O(1)$. Numerically, the offsets of the two zeros from $\alpha+\sqrt\alpha$ and
$\alpha-\sqrt\alpha$ are $0.452$ and $0.521$ at $\alpha=400$, and $0.466$ and $0.501$ at
$\alpha=1600$.
\end{example}

\section{The branch theorem on \texorpdfstring{$\Omega_F$}{Omega F}}\label{sec:branch}

Let $\theta=y\,d/dy$, and expand $c_j(h)=\sum_{n\ge0}p_n(j)h^n$ near $h=0$. Each $p_n$ is a
polynomial in $j$ of degree $2n$, with $p_1(j)=-\sigma_1(j)$ and
$p_2(j)=\frac12[\sigma_1(j)^2+\sigma_2(j)]$, where $\sigma_k(j)=\sum_{\ell\le j}\ell^k$, as in
\cite[Lemma~4.1]{ARD}. For a polynomial $P$ with transform $L_P$, the quantities of \cite{ARD}
are $R_P=-2p_1(\theta)L_P$ and $S_P=2p_2(\theta)L_P$. This correspondence suggests the definitions
\begin{equation}\label{eq:RS}
R=\theta(\theta+1)\LF=2y\LF'+y^2\LF'',\qquad
S=\tfrac1{12}\,\theta(\theta+1)(\theta+2)(3\theta+1)\LF,
\end{equation}
which make sense wherever $\LF$ is holomorphic.

\begin{lemma}\label{lem:qn}
Put $e^vf_\alpha(v)=\exp E(h,v)$, with
$E=\sum_{n\ge1}h^n\bigl(v^n/n-v^{n+1}/(n+1)\bigr)$ for $hv<1$, and let $q_n$ be the polynomials of
degree at most $2n$ defined by $\exp E=\sum_nq_n(v)h^n$ as formal series. Then:
\begin{enumerate}
\item $q_0=1$, $q_1(v)=v-\frac12v^2$, and for each $N$ there is $K_N$ with
$\bigl|e^vf_\alpha(v)-\sum_{n\le N}q_n(v)h^n\bigr|\le K_Nh^{N+1}(1+v)^{2N+2}$ for
$0\le v\le\sqrt\alpha$ and $\alpha\ge4$;
\item $\int_0^\infty e^{-v}q_n(v)v^j\,dv=j!\,p_n(j)$ for all $n,j\ge0$;
\item for $y\in\Omega_F$, $\int_0^\infty e^{-v}q_n(v)F(yv)\,dv=(p_n(\theta)\LF)(y)$.
\end{enumerate}
\end{lemma}

\begin{proof}
(1) The series for $E$ is $(\alpha-1)\log(1-v/\alpha)+v$ expanded in $v/\alpha$. Write $a=hv$ and
$b=hv^2$, so that $E=\sum_{n\ge1}\bigl(a^n/n-a^{n-1}b/(n+1)\bigr)=G(a,b)$, with $G$ analytic for
$|a|<1$ and linear in $b$. Put $t=h(1+v)^2$, so that $|a|,|b|\le t$. The polynomials $q_n(v)h^n$
are the homogeneous pieces of $\exp G$ of total degree $n$ in $(a,b)$, rewritten in $h$ and $v$.
For $t\le\frac14$, analyticity of $\exp G$ on the bidisk $\{|a|,|b|\le\frac12\}$ bounds the tail
beyond total degree $N$ by $Kt^{N+1}$. For $t>\frac14$ both sides are bounded on $v\le\sqrt\alpha$
(where $a\le\frac12$ and $b\le1$), so the bound holds with a larger constant. Since
$t^{N+1}=h^{N+1}(1+v)^{2N+2}$, this bound is (1).

(2) For fixed $j$, $\int_0^\alpha f_\alpha v^j\,dv=j!\,c_j(h)$ is analytic at $h=0$. By (1), and
since $\int_{\sqrt\alpha}^\infty$ is $O(h^\infty)$ on both sides, its Taylor coefficients are the
stated integrals.

(3) Integration by parts gives
$\theta\int e^{-v}w(v)F(yv)\,dv=\int e^{-v}(\mathcal Aw)(v)F(yv)\,dv$ with
$\mathcal Aw=(v-1)w-vw'$. Integrate over $[0,V_k]$ with $V_k\to\infty$ chosen so that the boundary
terms $e^{-V}Vw(V)F(yV)$ tend to $0$. Such a sequence exists because, for a polynomial $w$ of
degree $d$, $v^{d+1}\le e^{\varepsilon v}$ for large $v$, so $|e^{-v}vw(v)F(yv)|\le
Ce^{-(1-\varepsilon)v}|F(yv)|$, which is integrable. Hence
$p_n(\theta)\LF=\int e^{-v}(p_n(\mathcal A)1)F(yv)\,dv$. Taking $F=x^j$ shows that the polynomials
$p_n(\mathcal A)1$ and $q_n$ have the same moments $j!\,p_n(j)$ against $e^{-v}$. A polynomial $d$
all of whose moments vanish satisfies $\int e^{-v}d(v)^2\,dv=0$, so $p_n(\mathcal A)1=q_n$.
\end{proof}

\begin{theorem}\label{thm:branch}
Let $\lambda\in\Omega_F$ be a simple zero of $\LF$. There are $\delta>0$ and $\alpha_0$ such that
for $\alpha\ge\alpha_0$, $Q_\alpha[F]$ has exactly one zero $y_\alpha$ in $|y-\lambda|<\delta$. As
$h=1/\alpha\to0^+$, $y_\alpha\sim\lambda+\sum_{n\ge1}y_nh^n$ as an asymptotic expansion, where the
$y_n$ are obtained by formally solving $\sum_nh^n(p_n(\theta)\LF)(y)=0$. In particular,
writing $L=\LF$,
\begin{equation}\label{eq:CD}
C=\frac{R(\lambda)}{2L'(\lambda)}=\lambda+\frac{\lambda^2L''(\lambda)}{2L'(\lambda)},\qquad
D=-\frac{L''(\lambda)C^2-R'(\lambda)C+S(\lambda)}{2L'(\lambda)},
\end{equation}
and the corresponding zero of $J^\alpha F$ (that is, of $G_\alpha$) is
$r(\alpha)=\alpha\lambda+C+D/\alpha+O(\alpha^{-2})$.
\end{theorem}

\begin{proof}
Fix a compact disk $K\subset\Omega_F$ about $\lambda$ and $\varepsilon$ as in
Definition~\ref{def:Omega}. Split \eqref{eq:beta} at $v=\sqrt\alpha$. On $[0,\sqrt\alpha]$,
Lemma~\ref{lem:qn}(1) bounds the error of the order-$N$ truncation by
$K_Nh^{N+1}\int e^{-v}(1+v)^{2N+2}|F(yv)|\,dv=O(h^{N+1})$. On $[\sqrt\alpha,\infty)$, the bound
$f_\alpha(v)\le e^{-(1-h)v}$ and the slack $\varepsilon$ give
$O(e^{-(\varepsilon-h)\sqrt\alpha})=O(h^\infty)$, and likewise for the truncated series. With
Lemma~\ref{lem:qn}(3), this estimate shows that $Q_\alpha[F]\sim\sum_nh^np_n(\theta)\LF$ uniformly on $K$,
and by Cauchy's estimates the same holds for $y$-derivatives. Rouch\'e's theorem gives the unique
zero. If $Y_N=\lambda+\sum_{n\le N}y_nh^n$, then $Q_\alpha[F](Y_N)=O(h^{N+1})$, and
\[
Q_\alpha[F](Y_N)-Q_\alpha[F](y_\alpha)=(Y_N-y_\alpha)\int_0^1\partial_yQ_\alpha[F]\bigl(y_\alpha+
t(Y_N-y_\alpha)\bigr)\,dt,
\]
where the integral tends to $L'(\lambda)\ne0$ because $y_\alpha,Y_N\to\lambda$ and
$\partial_yQ_\alpha[F]\to L'$ uniformly near $\lambda$. So $y_\alpha-Y_N=O(h^{N+1})$. The first
two orders are the computation of \cite[Theorem~4.2]{ARD}, since $p_1$ and $p_2$ are unchanged,
and $R(\lambda)=\lambda(2L'(\lambda)+\lambda L''(\lambda))$ because $L(\lambda)=0$.
\end{proof}

\begin{remark}\label{rem:operator}
The asymptotic trajectory is determined by $\LF$ near $\lambda$; the Taylor coefficients of $F$
do not enter separately. Formally,
\[
Q_{1/h}[F]\sim c_\theta(h)\LF,\qquad
c_\theta(h)=\exp\Bigl(\sum_{n\ge1}\frac{(-1)^nh^n}n\,\sigma_n(\theta)\Bigr),
\]
where $\sigma_n(j)=\sum_{\ell\le j}\ell^n$ is the Faulhaber polynomial. This operator form
converges for polynomials and is asymptotic for entire functions. The intrinsic form of $C$ in
\eqref{eq:CD} is also stated for polynomials in \cite[Remark~4.5]{ARD}; for $P=x^2-x-1$ it gives
$C_P(1)=1+\frac46=\frac53$.
\end{remark}

\begin{example}\label{ex:exp2}
Let $F=e^x-2$. Then $\LF=(1-y)^{-1}-2$, $\Omega_F=\{\Re y<1\}$, $\lambda=\frac12$,
$\LF'(\lambda)=4$ and $\LF''(\lambda)=16$, so $C=1$. Exact rational arithmetic (with the recursion
of Lemma~\ref{lem:Phi}) gives
\[
\begin{split}
y_\alpha\sim\tfrac12&+h-2h^2+24h^3-440h^4+10720h^5\\
&-321472h^6+11358976h^7-460195200h^8+\cdots.
\end{split}
\]
For integer $n$, $J^n(e^x-2)=e^x-s_{n-1}(x)-2x^n/n!$, where $s_{n-1}$ is the Taylor polynomial of
$e^x$ of degree $n-1$, and its zero near $n/2$ is $n/2+1-2/n+24/n^2-\cdots$. Numerically, let
$Y_{12}$ be the series truncated after its $h^{12}$ term, with coefficients from the same
recursion. At $\alpha=400$, $800$, $1600$, and $3200$, the zero of
${}_1F_1(1;\alpha+1;\alpha y)-2$ computed to $70$ digits satisfies
$\alpha^2|y_\alpha-Y_{12}|<5\times10^{-12}$. This comparison is a finite test, not a uniform bound. For $F=\cos x-\frac12$ ($\lambda=1$) the same computation
gives $C=\frac12$ and $D=\frac38$. For $0<\delta<\frac12$, on $S=\{\Re y\le1-\delta\}$ we have
$|e^{yv}-2|\le3e^{(1-\delta)v}$,
so Theorem~\ref{thm:conv} gives uniform convergence there. Since $\LF\to-2$ at infinity, the
Rouch\'e argument of Theorem~\ref{thm:real} shows that, for large $n$, this zero is the only nonzero
zero of $J^n(e^x-2)$ in the half-plane $\Re x\le(1-\delta)n$.
\end{example}

\subsection{Multiple zeros}

At a multiple zero of $\LF$ the zeros split on the square-root scale, as for polynomials
\cite[Proposition~13.1]{ARD}.

\begin{proposition}\label{prop:hermite}
Let $\lambda\in\Omega_F\setminus\{0\}$ be a zero of $\LF$ of exact multiplicity $q\ge2$, and let
$x_1,\dots,x_q$ be the zeros of the Hermite polynomial $\He_q$. There is $\delta>0$ such that,
for large $\alpha$, $Q_\alpha[F]$ has exactly $q$ zeros in $|y-\lambda|<\delta$, and they are
$y_j=\lambda(1+x_j/\sqrt\alpha)+O(1/\alpha)$.
\end{proposition}

\begin{proof}
Fix $N\ge q$. By the proof of Theorem~\ref{thm:branch},
$Q_\alpha[F]=\sum_{n\le N}h^n\,p_n(\theta)\LF+O(h^{N+1})$ uniformly near $\lambda$, together with all
$y$-derivatives. The leading term of $p_n(j)$ is
$(-1)^nj^{2n}/(2^nn!)$, since $c_j(h)=\exp(-hj^2/2+\cdots)$ to leading order in $j$.

Put $y=\lambda+s\sqrt h$, so $\theta=(\lambda+s\sqrt h)\,h^{-1/2}\,d/ds$, and write
$\gamma=\LF^{(q)}(\lambda)/q!\ne0$. Then $\LF(\lambda+s\sqrt h)=h^{q/2}(\gamma s^q+O(\sqrt h))$. The
term $h^np_n(\theta)\LF$ is a differential operator of order $2n$ applied to a function with a
zero of order $q$. For $2n\le q$ it equals $h^{q/2}\gamma(-\lambda^2/2)^n\partial_s^{2n}s^q/n!$ up
to an additive error $O(h^{(q+1)/2})$, uniformly for bounded $s$; for $2n>q$ it is
$O(h^n)=O(h^{(q+1)/2})$. Summing and dividing by $h^{q/2}$,
\[
h^{-q/2}Q_\alpha[F](\lambda+s\sqrt h)\longrightarrow
\gamma\,e^{-\frac{\lambda^2}2\partial_s^2}s^q=\gamma\,\lambda^q\He_q(s/\lambda),
\]
uniformly for bounded $s$, with additive error $O(\sqrt h)$. The zeros of $\He_q$ are real and
simple. Factoring the limit on pairwise disjoint disks about the points $\lambda x_j$ and applying
Rouch\'e's theorem on each gives one zero $s_j=\lambda x_j+O(\sqrt h)$ for each $j$.

On the annulus $S\sqrt h\le|y-\lambda|=\rho\le\delta$ we have $|\LF|\ge c\rho^q$, while
\[
|Q_\alpha[F]-\LF|\le C\sum_{1\le n\le N}h^n\rho^{\max(q-2n,0)}+Ch^{N+1}\le c\rho^q/2
\]
once $S$ is large, since $N\ge q$. By Rouch\'e's theorem all $q$ zeros in $|y-\lambda|<\delta$ lie in
$|y-\lambda|<S\sqrt h$.
Since $s_j=\lambda x_j+O(\sqrt h)$, this estimate gives $y_j=\lambda+\sqrt h\,s_j=\lambda(1+x_j\sqrt h)+O(h)$.
\end{proof}

For example, for $\LF=(y-1)^2$, that is $F=1-2x+\frac12x^2$, the zeros are exactly
$1+2h\pm\sqrt{h(1+2h)}$ with $h=1/\alpha$. Proposition~\ref{prop:hermite} also shows that real limiting
zeros of higher multiplicity produce real zeros.

\begin{corollary}\label{cor:realmult}
In the setting of Theorem~\ref{thm:real}, let $\lambda\ne0$ be a real zero of $\LF$ of multiplicity
$q\ge2$ (for $q=1$ see Theorem~\ref{thm:real}). For all sufficiently large $\alpha$ the $q$ zeros of $G_\alpha$ near $\alpha\lambda$ are real and
simple, at $\alpha\lambda+\lambda x_j\sqrt\alpha+O(1)$.
Hence the number of nonzero real zeros of $G_\alpha$ equals the number of nonzero real zeros of
$\LF$, counted with multiplicity.
\end{corollary}

\begin{proof}
Since $F$ is real, $\LF$ is real on $\R$, and the zeros of $Q_\alpha[F]$ are symmetric under
conjugation. In the variable $s$ of the proof of
Proposition~\ref{prop:hermite}, the rescaled function converges locally uniformly to
$\gamma\lambda^q\He_q(s/\lambda)$, with $\gamma$ and $\lambda$ real, and its zeros $\lambda x_j$ are real
and simple. So a small disk about each $\lambda x_j$, which is invariant under conjugation, contains
exactly one zero for small $h$, and that zero is therefore real. Combine with
Theorem~\ref{thm:real}.
\end{proof}

\begin{example}\label{ex:hermite}
$F=4-\frac92e^x+e^{2x}$ has $\LF=4-\frac{9/2}{1-y}+\frac1{1-2y}$, with a double zero at
$\lambda=\frac14\in\Omega_F=\{\Re y<\frac12\}$. Numerically, the two zeros satisfy
$\sqrt\alpha(y-\lambda)/\lambda=+1.042$ and $-0.959$ at $\alpha=6400$, against the zeros $\pm1$
of $\He_2$, as Proposition~\ref{prop:hermite} predicts.
\end{example}

\section{Divergence, Borel summability, and resurgence}\label{sec:borel}

For polynomials the series $\sum y_nh^n$ converges \cite{ARD}; for $P=x^2/2-3x+2$ the computed
$|y_n|^{1/n}$ stay below $6.6$ through $n=14$. For $F=e^x-2$ the coefficients of
Example~\ref{ex:exp2} appear to grow factorially. Under explicit hypotheses, this section proves
that the expansion is Gevrey-1, Borel summable, and resurgent, and it proposes a large-order
formula. The first step is an exact expansion of $Q$ in its poles.

Write
\[
\zeta(w)=1+\log w-w=-\phi(w),\qquad \phi(w)=w-1-\log w,
\]
and let
\[
\Delta=\{w:|w|<1,\ |we^{1-w}|<1\}
\]
be the region inside the inner loop of the Szeg\H{o} curve of Theorem~\ref{thm:szego}. Its
intersection with the real axis is the interval $(-W_0(e^{-1}),1)$, where
$-W_0(e^{-1})=-0.27846454\ldots$.

\begin{proposition}\label{prop:poleexp}
For every polynomial $F$ and every $y$, and for every exponential polynomial
$F=\sum_kP_k(x)e^{\mu_kx}$ with polynomial $P_k$ and every $y$ with $\mu_ky\in\Delta$ for all
$\mu_k\ne0$,
\begin{equation}\label{eq:poleexp}
Q_{1/h}[F](y)=\sum_{\ell\ge0}\frac{\ell^\ell y^\ell F^{(\ell)}(-\ell y)}{\ell!\,(1+\ell h)}
\qquad\bigl(h\notin\{0,-1,-\tfrac12,-\tfrac13,\dots\}\bigr),
\end{equation}
with $0^0=1$, the series converging absolutely and locally uniformly. At $h=0$ the series equals
$\LF(y)$. Hence, for $\Re h>0$,
\begin{equation}\label{eq:borelQ}
Q_{1/h}[F](y)=\frac1h\int_0^\infty e^{-\xi/h}B_F(\xi,y)\,d\xi,\qquad
B_F(\xi,y)=\sum_{\ell\ge0}\frac{\ell^\ell y^\ell F^{(\ell)}(-\ell y)}{\ell!}\,e^{-\ell\xi},
\end{equation}
and the $h$-expansion of $Q$ has coefficients
$(-1)^n\sum_\ell\ell^{\ell+n}y^\ell F^{(\ell)}(-\ell y)/\ell!$. For $F=e^{\mu x}$, with
$w=\mu y\in\Delta$,
\begin{equation}\label{eq:lambert}
B(\xi,w)=\frac1{1+W_0\bigl(-we^{-w-\xi}\bigr)},
\end{equation}
which for $w\ne0$ is holomorphic on $\Re\xi>a(w):=\log|we^{1-w}|$, bounded on
$\Re\xi\ge a(w)+\eta$ for every $\eta>0$ (locally uniformly in $w$), and has exactly the
singularities $\zeta(w)+2\pi ik$, $k\in\Z$, all on the line $\Re\xi=a(w)<0$; for $w=0$,
$B\equiv1$. Each singularity is an inverse square-root branch point:
$B\sim(2(\xi-\zeta(w)-2\pi ik))^{-1/2}$, so $B$ is unbounded near the line.
\end{proposition}

\begin{proof}
For a polynomial of degree $m$, $h\mapsto Q_{1/h}[F](y)$ is rational, with at most simple poles at
$h=-1/\ell$, $\ell\le m$, and tends to $a_0=F(0)$ as $h\to\infty$, since $c_j(h)\to0$ for $j\ge1$.
Its residues follow from Proposition~\ref{prop:poles}, using $d\alpha=-dh/h^2$, and the
partial-fraction expansion is \eqref{eq:poleexp}.

For $F=e^{\mu x}$, put $s=we^{-w}$. Then \eqref{eq:poleexp} reads
$\sum_\ell(\ell s)^\ell/(\ell!(1+\ell h))$. Its terms are $O((e|s|)^\ell\ell^{-1/2})$, and
$e|s|=|we^{1-w}|<1$ on $\Delta$. Writing $1/(1+\ell h)=h^{-1}\int_0^\infty e^{-\xi/h}e^{-\ell\xi}\,
d\xi$ gives \eqref{eq:borelQ} with $B=\kappa(se^{-\xi})$, where
$\kappa(a)=\sum_\ell(\ell a)^\ell/\ell!=1/(1+W_0(-a))$ for $|a|<1/e$ \cite{Corless}. On the other
hand, for $0<w<1$ the substitution $1-u=e^{-t}$ in \eqref{eq:beta} gives
$Q=h^{-1}\int_0^\infty e^{-\phi_w(t)/h}\,dt$ with $\phi_w(t)=t-w(1-e^{-t})$ increasing. Putting
$\xi=\phi_w(t)$ and solving for $t$ with $W_0$ gives the same integrand
$dt/d\xi=1/(1+W_0(-we^{-w-\xi}))$. So \eqref{eq:poleexp} holds for $0<w<1$ and $h>0$. Both sides
are meromorphic in $h$ on $\C\setminus\{0\}$ with poles only at $-1/\ell$, so the identity theorem
extends it to all such $h$. Both sides are holomorphic in $w\in\Delta$, which is connected, and the
identity extends in $w$. Exponentials with
polynomial coefficients follow by differentiating in $\mu$, and sums by linearity.

On $\Re\xi>a(w)$ the argument $u=-we^{-w-\xi}$ satisfies $|u|<1/e$, where $W_0$ is
holomorphic with $|W_0|<1$; on $\Re\xi\ge a(w)+\eta$ one has $|u|\le e^{-1-\eta}$, where $1+W_0$ is
bounded away from $0$. As $\xi$ approaches the line, $u$ reaches $-1/e$, the only branch point,
exactly at $\xi=\zeta(w)+2\pi ik$, and there $1+W_0(u)\sim\sqrt{2(1+eu)}$.
\end{proof}

So $Q$ is a convergent sum of simple poles accumulating at $h=0$ from the left. Its Borel
transform in $h$ is the Dirichlet series of the residues, and the abscissa of that series is the
line of Borel singularities. For a polynomial the sum is finite, $B_F$ is an exponential
polynomial in $\xi$, and the expansion converges.

Proposition~\ref{prop:poleexp} covers $\Delta$. To go beyond it, let
\[
\Sigma_S=\{w:we^{1-w}\in[1,\infty)\},
\]
the set of $w$ for which some singularity $\zeta(w)+2\pi ik$ lies on $[0,\infty)$. Let $U$ be the
connected component of $\{\Re w<1\}\setminus\Sigma_S$ that contains $(0,1)$. Then $U\supset\Delta$
and $U\supset(-\infty,1)$. On the imaginary axis, $iv\in U$ for $|v|<\pi/2$, while
$\pm i\pi/2\in\Sigma_S$, on arcs of $\Sigma_S$ that run from $w=1$ to $-\infty\pm i\pi$.

\begin{theorem}\label{thm:summable}
\begin{enumerate}
\item For $w\in U$ and $\Re h>0$,
\[
Q_{1/h}[e^{\mu x}](y)=\frac1h\int_0^\infty e^{-\xi/h}B(\xi,w)\,d\xi,\qquad w=\mu y,
\]
where
$B(\cdot,w)$ is the continuation of \eqref{eq:lambert} from $(0,1)$. This continuation is holomorphic and bounded
on a strip about $[0,\infty)$, locally uniformly in $w$. Hence the $h$-expansion of
$Q_{1/h}[e^{\mu x}](y)$ is Gevrey-1 and $1$-summable in the direction $\arg h=0$, with sum $Q$,
locally uniformly in $w\in U$ together with its $w$-derivatives.
\item Let $F=\sum_kP_k(x)e^{\mu_kx}$ be an exponential polynomial, and let $\lambda$ be a simple zero of $\LF$ with
$\mu_k\lambda\in U$ for every $\mu_k\ne0$. Then the expansion $\lambda+\sum_ny_nh^n$ of
Theorem~\ref{thm:branch} is Gevrey-1 and $1$-summable in the direction $\arg h=0$, and its Borel
sum is the zero $y_\alpha$, $h=1/\alpha$, for all large $\alpha$.
\end{enumerate}
In particular this holds for every exponential polynomial with real exponents and every real
simple zero $\lambda\in\Omega_F$, and for $\cos x-c$ whenever its zero $\lambda=\sqrt{1/c-1}$ is
less than $\pi/2$.
\end{theorem}

Here $1$-summability in the direction $\arg h=0$ is meant in the sense of Nevanlinna and Sokal
\cite{SokalWatson}: the function is holomorphic on a disk $C_R=\{\Re(1/h)>1/R\}$ and satisfies
Gevrey-1 remainder bounds $|f(h)-\sum_{n<N}f_nh^n|\le K\sigma^NN!\,|h|^N$ uniformly there;
equivalently, the Borel transform continues to a strip about $[0,\infty)$ with exponential bounds
and $f$ is its Laplace transform. Remark~\ref{rem:sector} below upgrades this to continuation in a
sector about $[0,\infty)$.

\begin{proof}
(1) For $0<w<1$ this is the computation in the proof of Proposition~\ref{prop:poleexp}, with
$\phi_w'\ge1-w>0$, so that $B$ is holomorphic on a strip. In general, $B$ can be singular only
where $1+W(u)=0$ on some branch of $W$, with $u=-we^{-w-\xi}$, which happens only at $u=-1/e$,
that is, at $\xi=\zeta(w)+2\pi ik$. As $w$ moves in $U$, none of these points crosses $[0,\infty)$,
by the definition of $U$. So $B$ continues to a neighborhood of $[0,\infty)$, and by compactness and
the decay of $u$ as $\Re\xi\to\infty$, to a common strip for $w$ in a compact subset of $U$. The continuation stays bounded there, because $u\to0$ as
$\Re\xi\to\infty$, and on every branch $1+W(u)$ then tends to $1$ or to $\infty$. Both sides of
the identity are holomorphic in $w\in U$ and agree on $(0,1)$. A Laplace integral of a function
holomorphic and bounded on a strip about $[0,\infty)$ is holomorphic on a disk
$\{\Re(1/h)>1/R\}$ and satisfies the Gevrey-1 remainder bounds there, which characterize
$1$-summability in the direction $0$ \cite{SokalWatson,Balser}.

(2) The polynomial part of $F$ contributes functions holomorphic near $h=0$. Each exponential
term contributes a $\mu$-derivative of (1), uniformly for $y$ on a small circle $|y-\lambda|=r$.
There $Q$ is bounded away from $0$ for small $h$, and
\[
y_\alpha=\frac1{2\pi i}\oint_{|y-\lambda|=r}y\,\frac{\partial_yQ_\alpha[F](y)}{Q_\alpha[F](y)}\,dy.
\]
Functions with uniform Gevrey-1 remainder bounds on $C_R$ form an algebra: for a product the
bounds follow from the Cauchy product of the expansions, and for a quotient by a function bounded
away from $0$ on $C_R$ from the geometric series. The bounds for $Q$ and $\partial_yQ$ hold
uniformly in $y$ on the circle (Cauchy's estimates in $y$), and on $C_R$ with $R$ small, $Q$ is
bounded away from $0$ there. So the integrand, uniformly in $y$, and hence $y_\alpha$, satisfy
such bounds, and $y_\alpha$ is the Borel sum of its expansion. For real
data, $\mu_k\lambda<1$ puts every $\mu_k\lambda$ in $(-\infty,1)\subset U$. For $\cos x$,
$\mu=\pm i$, and $\pm i\lambda\in U$ when $\lambda<\pi/2$.
\end{proof}

\begin{remark}[A sector on $U$]\label{rem:sector}
Let $K\subset U$ be compact. For $\Re\xi>T$, with $T$ large, $|we^{-w-\xi}|<1/(2e)$ for $w\in K$,
and there $B=1/(1+W_0(u))$ is bounded, since $W_0$ is holomorphic on $|u|<1/e$ and the continued
values agree with $W_0$ by the identity theorem in $w$. On the segment $[0,T]$ the singular points
stay a positive distance away. So $B(\cdot,w)$ continues holomorphically and boundedly to a narrow
sector $|\arg\xi|<\eta$, uniformly for $w\in K$, and with $w$-derivatives on a slightly larger
compact set. Rotating the Laplace ray within this sector gives Gevrey-1 asymptotics on an $h$-sector
of opening slightly greater than $\pi$, so the expansion of $Q_{1/h}[e^{\mu x}](y)$ is
$1$-summable in the sectorial sense of \cite{Balser}. The quotient argument of part~(2), on a smaller
sector, or the implicit function theorem of \cite{Nikolaev}, gives the same for the zero branch.
\end{remark}

\subsection{Resurgence of the zero branches}

\begin{theorem}\label{thm:resurgent}
Let $F=b_0+\sum_kb_ke^{\mu_kx}$ be an exponential sum, let $\lambda\ne0$ be a simple zero of $\LF$
with $\mu_k\lambda\in U$ for every $\mu_k\ne0$, and put $\zeta_k=\zeta(\mu_k\lambda)$. Suppose that the
points $\zeta_k+2\pi ij$, $j\in\Z$, lie in a closed discrete set $\Omega\subset\C$ that contains
$0$ and is stable under addition. This condition holds, for instance, when the real parts $\Re\zeta_k$ are
all nonzero and of the same sign, with $\Omega$ the additive semigroup generated by $0$ and these
points. Then the Borel transform of the zero branch $\sum_ny_nh^n$ of Theorem~\ref{thm:branch} is
$\Omega$-continuable: the Borel transform continues analytically along every path $\gamma\colon[0,1]\to\C$ with
$\gamma(0)=0$ and $\gamma((0,1])\subset\C\setminus\Omega$.
\end{theorem}

The set $\Omega$ is a set of allowed singularities; the theorem does not assert that every point of
$\Omega$ is a singularity of the Borel transform. If $\lambda=0$ (when $F(0)=0$), the branch is
pinned at the origin and is identically zero.

\begin{proof}
By hypothesis, $\Omega$ is closed, discrete, and stable under addition, and it contains $0$;
these properties are the hypotheses of Sauzin's framework \cite{Sauzin}. When the $\Re\zeta_k$ have one strict
sign, the semigroup generated by $0$ and the points $\zeta_k+2\pi ij$ is such a set.

Expand $Q_{1/h}[F](\lambda+t)=\sum_{m\ge0}Q_m(h)t^m$ as a formal series in $h$ and $t$. By
Theorem~\ref{thm:summable}(1), each exponential contributes the Borel transform
$B(\xi,\mu_k(\lambda+t))$ with $B(\xi,w)=(1+W(-we^{-w-\xi}))^{-1}$. On every sheet, $B(\cdot,w)$
is singular only where $1+W_j(u)=0$, with $u=-we^{-w-\xi}$, that is, at $u=-1/e$, which means
$\xi\in\zeta(w)+2\pi i\Z$; the branch point $u=0$ of $W_j$, $j\ne0$, corresponds to $\xi=\infty$.

Let $\gamma$ be such a path, and after leaving a small disk about $0$ let it avoid a
$\delta$-neighborhood of $\Omega$.
For $|w-\mu_k\lambda|\le r$ with $r$ small, the moving singular points $\zeta(w)+2\pi ij$ stay
within $\delta/2$ of $\zeta_k+2\pi ij\in\Omega$. So $B$ continues along $\gamma$, jointly
holomorphically in $(\xi,w)$. Covering each compact family of such paths by finitely many charts
makes the radius $r$ uniform, and Cauchy's estimates in $w$ then show that the Borel transform of
each $Q_m$ is $\Omega$-continuable, with bounds on Sauzin's compact sets of the form $Cr^{-m}$. Passing
from the normalization $h^{-1}\int e^{-\xi/h}B\,d\xi$ to Sauzin's replaces $B$ by its
$\xi$-derivative, which does not affect continuability or these bounds. Hence
$Q_{1/h}[F](\lambda+t)$, written in $z=1/h$, belongs to the algebra
$\widetilde{\mathscr R}_\Omega\{t\}$ of \cite{Sauzin}.

Since $Q_0(0)=\LF(\lambda)=0$ and $Q_1(0)=\LF'(\lambda)\ne0$, Sauzin's implicit function theorem
\cite[Theorem~4]{Sauzin} shows that the solution $t(h)=\sum_{n\ge1}y_nh^n$ is $\Omega$-resurgent.
\end{proof}

The sign condition holds in all the examples below. For $e^x-c$ with $c>1$, and for the pair of
exponentials in Table~\ref{tab:largeorder}, $\Re\zeta<0$. For $\cos x-\frac12$, with
$\mu\lambda=\pm i$, one has $\zeta(\pm i)=1\pm i(\frac\pi2-1)$, so $\Re\zeta=1>0$ for both
exponentials.

\subsection{Large-order behavior}

For $H=Q_{1/h}[e^{\mu x}](y)\sim\sum_ng_n(w)h^n$, where the $g_n$ are the rational functions of
Lemma~\ref{lem:Phi}, the inverse square root at the nearest singularity gives, by singularity
analysis,
\[
g_n(w)=\frac{\Gamma(n+\frac12)}{\sqrt\pi\,\sqrt{-2\zeta(w)}}\,\zeta(w)^{-n}\bigl(1+O(n^{-1})\bigr),
\qquad0<w<1.
\]
At $w=\frac12$ the ratios $g_n/(ng_{n-1})$ are $-5.0482$, $-5.1343$ and $-5.1558$ at
$n=20,60,120$, tending to $1/\zeta(\frac12)=-5.1774$. For a zero branch the law contains an
additional factor.

\begin{conjecture}\label{conj:largeorder}
Let $F=b_0+\sum_kb_ke^{\mu_kx}$ be an exponential sum, let $\lambda\ne0$ be a simple zero of $\LF$
with $\mu_k\lambda\in U$, and let $C=y_1$ be as in \eqref{eq:CD}. Let $S_{\min}$ be the set of pairs
$(k,\zeta)$ with $\zeta=\zeta(\mu_k\lambda)+2\pi ij$ of least modulus $\rho$, the value of
$\log(\mu_k\lambda)$ being fixed by continuation from $(0,1)$. Then
\begin{gather*}
y_N=\Gamma(N+\tfrac12)\sum_{(k,\zeta)\in S_{\min}}A_{k,\zeta}\,\zeta^{-N}
+O\bigl(\Gamma(N-\tfrac12)\rho^{-N}\bigr),\\
A_{k,\zeta}=-\frac{b_k\,e^{-(1/\lambda-\mu_k)C}}{\LF'(\lambda)\sqrt\pi\,\sqrt{-2\zeta}}.
\end{gather*}
Here the square root is fixed by radial continuation from the principal branch at $\zeta$.
\end{conjecture}

A second, separate question is whether the Borel transform of the zero branch is singular at the
points $2\zeta,3\zeta,\dots$ for $(k,\zeta)\in S_{\min}$; we state it as part of
Problem~1 in Section~\ref{sec:open}.

The error is additive because contributions of several nearest singularities can cancel. If
Conjecture~\ref{conj:largeorder} holds and the combined amplitude at a nearest action is nonzero,
the branch expansion has radius of convergence zero; for $e^x-2$ the amplitude is
$-0.08348556797\ldots$. The multiples $2\zeta,3\zeta,\dots$ can also be singular points of the Borel transform of $Q$ itself
when the actions are resonant: for $w_1=\frac12$ and the root $w_2\approx0.357402956$ in
$(0,\frac12)$ of $\zeta(w_2)=2\zeta(w_1)$, the exponential sum
$F=e^{w_1x}+e^{w_2x}-(1-w_1)^{-1}-(1-w_2)^{-1}$ has the simple zero $\lambda=1$ of $\LF$, and the
input already has a singularity at $2\zeta(w_1)$. Sauzin's theorem confines the singularities to
$\Omega$ but does not show that a given point of $\Omega$ is singular; that conclusion requires the
nonvanishing of the corresponding Stokes constants.

For $F=e^{\mu x}-c$ one has $(1/\lambda-\mu)C=1$, so the factor is $e^{-1}$ for every $c$.

\emph{Formal derivation.} Substitute $y=\lambda+\sum_ny_nh^n$ into the late terms
$h^ng_n(\mu_ky)$. Since $\zeta(\mu y)^{-n}$ depends on $y$, the shift $y-\lambda=Ch+O(h^2)$
multiplies the term of order $N$ by $\exp(-N\partial_y\log\zeta\cdot Ch)$. The contributions of
order $N$ come from $n=N-j$, $j=0,1,\dots$, and sum to
\[
\sum_{j\ge0}\frac{(-\mu\zeta'(\mu\lambda)C)^j}{j!}=e^{-(1/\lambda-\mu)C},
\qquad\text{since }\mu\zeta'(\mu\lambda)=\frac1\lambda-\mu.
\]
The order-$N$ equation then gives $y_N$. We have not proved this law. A proof would need uniform
singularity-analysis bounds for the coefficients of $Q$ near $\lambda$, combined with Lagrange
inversion for the implicit branch.

\emph{Numerical evidence.} Table~\ref{tab:largeorder} compares exact rational coefficients with
the prediction. When a single real $\zeta$ is nearest, we give the ratio of $y_N$ to the leading
term at the largest order, after three Richardson extrapolations in $1/N$. When a conjugate pair is
nearest, the two terms interfere and the ratio is not informative, so we give the additive error
divided by the modulus of one term; this error is a few percent and consistent with an $O(1/N)$
correction, but it is not a precise test.

\begin{table}[ht]
\caption{The large-order law of Conjecture~\ref{conj:largeorder}.}\label{tab:largeorder}
\small
\begin{tabular}{@{}lll@{}}
\toprule
$F$ & orders & comparison\\
\midrule
$e^x-\frac54,\ e^x-2,\ e^x-3$ \quad($\lambda=\frac15,\frac12,\frac23$) & $N\le80$ & ratio $1.0000018$, $1.0000019$, $1.0000019$\\
$e^x+e^{x/3}-\frac{16}5$ \quad($\lambda=\frac12$, $C=\frac{67}{70}$) & $N\le50$ & ratio $1.000018$\\
$e^x-\frac56$ \quad($\lambda=-\frac15$; conjugate pair $\zeta$) & $N\le60$ & additive error $6\%$ of one term\\
$\cos x-\frac12$ \quad($\lambda=1$, $\mu=\pm i$, $C=\frac12$) & $N\le46$ & additive error $4\%$ of one term\\
\bottomrule
\end{tabular}
\end{table}

Without the factor $e^{-(1/\lambda-\mu)C}$, which is $e^{-1}\approx0.368$ for $e^x-c$, the ratios
in the first row would tend to $e^{-1}$ instead of $1$. For $F=e^x-2$ the leading term is
$y_N\approx-0.08349\,\Gamma(N+\frac12)(-5.1774)^N$.

\begin{remark}[The direction of the Borel connection]\label{rem:direction}
Passing from $F$ to $\LF$ multiplies Taylor coefficients by $j!$. In the language of
summability theory, where the Borel transform divides by $n!$ and a Laplace integral restores it,
this multiplication is the Laplace step; P\'olya's Borel transform $B_F$ of Proposition~\ref{prop:Omega}(1) is
itself a Laplace transform of $F$, so the two conventions agree. Applied to a factorially
divergent series, the transform makes the divergence worse, not better. Borel summation enters
elsewhere, in the integration order, where Theorem~\ref{thm:summable} places it. The two Borel
problems should be kept apart: one is in the spatial variable $y$ and concerns the growth of $F$;
the other is in $h=1/\alpha$ and concerns the poles of Proposition~\ref{prop:poles}.
\end{remark}

\begin{remark}[Stokes data and the Szeg\H{o} curves]\label{rem:stokes}
We give a leading local model only, without a global determination of branches and cut
orientations. Up to orientation, the singularity of \eqref{eq:lambert} at $\zeta(w)$ has
discontinuity $2(2(\xi-\zeta))^{-1/2}$ across its cut, and the Laplace transform of this
discontinuity is
\[
\frac1h\int_\zeta^\infty e^{-\xi/h}\frac{2\,d\xi}{\sqrt{2(\xi-\zeta)}}=\sqrt{2\pi\alpha}\,
e^{-\alpha\zeta(w)}.
\]
To leading order this is the term $E_\alpha(w)$ of \eqref{eq:Ealpha}, which drives the balance
law of Corollary~\ref{cor:balance}. So for one exponential against a nonvanishing rational part,
the zeros lie where the Stokes contribution of the nearest Borel singularity is as large as the Borel
sum: on the anti-Stokes curve $\Re\zeta(w)=0$, which is the Szeg\H{o} curve, and on the side of
$\Sigma_S$ where that contribution is present. For sums the picture is different: two growing
exponentials can tie at positive height (Proposition~\ref{prop:ties}(1)), and zeros of the rational
part can lie inside $\Delta$. Inside $\Delta$ every singularity of a single exponential lies in
$\Re\xi<0$, and $Q_{1/h}[e^{\mu x}]$ has no zeros on compact subsets of $\Delta$ for large
$\alpha$. At the corner $w=1$ the singularity
$\zeta(1)=0$ reaches the origin, the expansion loses uniformity on the scale $|w-1|\asymp h^{1/2}$,
and the profile becomes the error function of Remark~\ref{rem:corner}. Indeed
$\sqrt h\,Q_{1/h}[e^x](1+\eta\sqrt h)\to\sqrt{\pi/2}\,e^{\eta^2/2}\erfc(-\eta/\sqrt2)$ with error
$O(\sqrt h)$; numerically the difference at $h=10^{-5}$ is about $10^{-3}$ for $|\eta|\le1$. This
is the classical incomplete-gamma transition \cite{Temme,Nemes}.
\end{remark}

\begin{remark}[Finite degree and the passage to the limit]\label{rem:finite}
For a polynomial $P$ of degree $m$ with $P(0)\ne0$, all $m$ zeros of $Q$ collapse to $0$ at
$h=-1/m$ in a single cycle (the Eisenstein factor in the proof of
\cite[Proposition~10.12]{ARD}): the cleared equation at $h=-1/m$ has a nonzero linear term in
$h+1/m$ and a nonzero $y^m$ term. A branch starting at a simple zero of $L_P$ and continued along
the segment from $0$ toward $-1/m$ therefore meets a singularity no later than $-1/m$, so for $m\ge2$ the radius of convergence of
$\sum y_nh^n$ is at most $1/m$; for $m=1$ the branch is entire. The radius equals $1/m$ unless a
collision on the principal sheet is nearer, and when $h=-1/m$ is the only singularity on the
circle of convergence, $y_n\sim K(-m)^nn^{-1-1/m}$; with several singularities on that circle
their contributions add and may cancel. For $L_P=y^2+y-2$ the only other discriminant zero is
$h=-9/10$, and the computed ratios $y_{n+1}/y_n$ tend to $-2$ with fitted power $n^{-1.49}$.

For the truncations $P_N=\sum_{j\le N}x^j/j!-2$ of $e^x-2$, the radius of the branch near
$\frac12$ is therefore at most $1/N$,
and numerically $|y_n|^{1/n}\approx N$ at $n=39$ for $N=20,40$. The coefficients agree with those
of the limit $e^x-2$ to $1\%$ for $n\le2,8,20$ when $N=20,40,80$, that is, for $n$ up to about
$N/4$. In terms of \eqref{eq:poleexp}, the truncation keeps the first $N$ possible poles, with residues
that converge to those of $e^x-2$, and the Borel singularity at $\zeta(\frac12)$ emerges as the
abscissa of the limiting Dirichlet series.
\end{remark}

\section{Zeros outside \texorpdfstring{$\Omega_F$}{Omega F}: Szeg\H{o}-type curves}\label{sec:szego}

For $F=e^x$,
$Q_\alpha[e^x](y)={}_1F_1(1;\alpha+1;\alpha y)=\alpha(\alpha y)^{-\alpha}e^{\alpha y}\gamma(\alpha,
\alpha y)$ \cite[8.5.1]{DLMF}. For integer $n$, $J^ne^x=e^x-s_{n-1}(x)$ is the Taylor remainder of
the exponential series. Here $\LF=1/(1-y)$ has no zeros, so by Corollary~\ref{cor:hurwitz} no zero
has a limit point in $\Omega_F=\{\Re y<1\}$.

With $\phi(w)=w-1-\log w$ as before, $|we^{1-w}|=1$ exactly when $\Re\phi(w)=0$. Let
\[
\Sigma_+=\{w:\Re\phi(w)=0,\ |w|>1\},
\]
the two outer branches of this curve, which leave $w=1$ into $\Re w>1$ and run to infinity.

\begin{theorem}[Szeg\H{o} \cite{Szego}]\label{thm:szego}
The nonzero zeros of the normalized remainders $e^{nz}-s_n(nz)$ (which vanish to order $n+1$ at
$z=0$) accumulate exactly on
$\{|ze^{1-z}|=1,\ |z|\ge1\}=\Sigma_+\cup\{1\}$, and those of the normalized partial sums $s_n(nz)$
on $\{|ze^{1-z}|=1,\ |z|\le1\}$.
\end{theorem}

Hence the scaled zeros of $J^ne^x$ accumulate exactly on $\Sigma_+\cup\{1\}$. Finer asymptotics of
the zeros of $\gamma(a,\lambda a)$ in the complex $\lambda$-plane, for large real $a$, are given by
Temme \cite{Temme} (see also \cite[\S8.13(ii)]{DLMF}); they cover noninteger orders as well.

\begin{remark}\label{rem:balance}
Newton's method from a grid finds a sample of zeros of $Q_n[e^x]$ for $n=30$ and $60$. All of
them satisfy the refined balance $n\Re\phi(w)=-\log\bigl(\sqrt{2\pi n}\,|w-1|\bigr)$ to within
$0.005$ and $0.003$, respectively. This relation is the balance $1/(1-w)+\Gamma(n+1)(nw)^{-n}e^{nw}\approx0$
between the continuation of the Laplace part and the endpoint term, proved in
Corollary~\ref{cor:balance}: the zeros approach $\Sigma_+$ at rate $O(\log n/n)$ locally uniformly
away from $w=1$. Near $w=1$, zeros of fixed index counted from the corner lie at distance of
order $n^{-1/2}$.
\end{remark}

\begin{remark}[The corner $w=1$]\label{rem:corner}
Near $w=1$, zeros of fixed index counted from the corner lie at distance of order $n^{-1/2}$ from
the corner of $\Sigma_+$, on the side
$\Re w>1$, and their positions are governed by the zeros of $\erfc$. This law follows from the uniform
expansion of the normalized incomplete gamma function $e^{-x}(e^x-s_{n-1}(x))=\gamma(n,x)/\Gamma(n)$
\cite{Temme}. For the partial sums the corresponding law is due to Newman and Rivlin
\cite{NR,NRcorr}.
\end{remark}

\begin{figure}[ht]
\centering
\includegraphics[width=\textwidth]{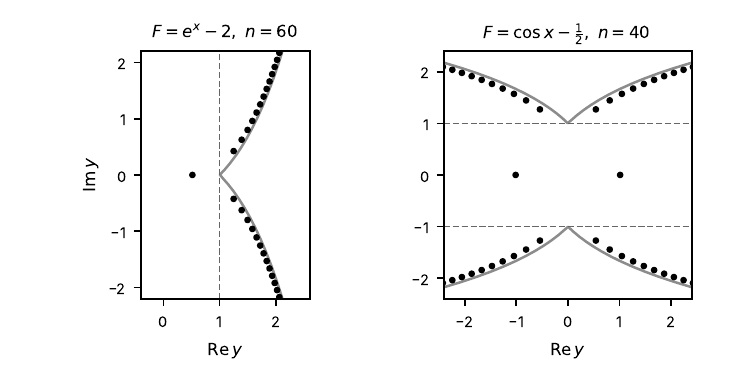}
\caption{Scaled zeros (black dots), computed numerically in the plotted windows, with the
predicted curves (solid gray). Dashed lines bound $\Omega_F$. Left: one zero converges to $\lambda=\frac12\in
\Omega_F$; the rest lie near $\Sigma_+$. Right: two real zeros converge to $\pm1$; the rest lie
near $\pm i\Sigma_+$.}\label{fig:zeros}
\end{figure}

For $F=e^x-2$, one zero approaches $\frac12$, at the scale $1/n$ of Example~\ref{ex:exp2}: at
$n=60$ it lies at $0.516198$, as that example predicts. The other computed zeros lie near the outer
curve $\Sigma_+$ (Figure~\ref{fig:zeros}). For $F=\cos x-\frac12$ the two exponentials $e^{\pm ix}$ are active in
the disjoint half-planes $\mp\Im y>1$. At $n=40$ the complex zeros found lie near the rotated
copies $\pm i\Sigma_+$, which leave the poles $\pm i$ of $\LF$, and the real zeros are the two
predicted by Example~\ref{ex:cos}.

Zeros outside $\Omega_F$ need not lie near such curves. Outside $\Omega_F$ the endpoint term of an
exponential is present, but it can be exponentially small, and then $Q_n$ is close to the
rational continuation of $\LF$.

\begin{example}\label{ex:beyond}
Let $F=e^x+b$ with $b=0.2-0.6i$. Then $\LF=1/(1-y)+b$ vanishes at $y_0=1+1/b=1.5+1.5i$. This point
is not in $\Omega_F$, since $\Re y_0>1$, but $\Re\phi(y_0)=-0.252<0$, so the endpoint term there
is exponentially small. Numerically, zeros of $Q_n[F]$ converge to $y_0$, and $n(y_n-y_0)$ tends to
the intrinsic $C=y_0/(1-y_0)=-1.2+0.6i$ of Theorem~\ref{thm:branch}. Theorem~\ref{thm:onexp}(3)
proves this.
\end{example}

For an exponential sum $F=\sum_kb_ke^{\mu_kx}$ with distinct $\mu_k$ and $b_k\ne0$, call $k$
\emph{active} at $y$ if $\mu_k\ne0$ and $\Re(\mu_ky)>1$. Let
\[
M_F(y)=\max\bigl(\{0\}\cup\{\Re\phi(\mu_ky):k\text{ active at }y\}\bigr).
\]
$M_F$ is continuous, because on the boundary line $\Re(\mu_ky)=1$ of the active region,
$\Re\phi(\mu_ky)=-\log|\mu_ky|\le0$. Let $U_F$ be the interior of the set where the maximum is
attained by $0$ alone, and let $\Gamma_F$ be the closure of the set where it is attained at least
twice. Since $\{M_F>0\}$ lies in the union of the active half-planes, whose closures do not meet
$\Omega_F$, we have $\Omega_F\subseteq U_F$.

\begin{theorem}[Limit zero set]\label{thm:limitset}
Let $F=\sum_kb_ke^{\mu_kx}$ with distinct $\mu_k$, all $b_k\ne0$ and some $\mu_k\ne0$. The limit
points in $\C$ of the scaled zeros of $J^\alpha F$, as $\alpha\to\infty$ through the reals, are the
zeros in $U_F$ of the rational function $R_F=\sum_kb_k/(1-\mu_ky)$, together with $\Gamma_F$. At a
simple zero of $R_F$ in $U_F$, the conclusion of Theorem~\ref{thm:branch} holds with $\LF$
replaced by $R_F$.
\end{theorem}

For a polynomial there are no exponentials, $U_F=\C$, $\Gamma_F=\emptyset$, and the limit set is the
zero set of $L_P$, as in \cite{BCD}. For $e^x$ the theorem reduces to Theorem~\ref{thm:szego}. The theorem is
proved for one exponential plus a constant in Section~\ref{sec:oneexp} (Theorem~\ref{thm:onexp}),
and in general in Section~\ref{sec:general} (Theorem~\ref{thm:general},
Corollary~\ref{cor:limitset} and Theorem~\ref{thm:beyond}).

\subsection{A function of order two}
For $F$ of order greater than $1$, the natural scale for $\log|Q_\alpha[F]|$ changes. For the
Gaussian the limit set can be found directly.

\begin{proposition}\label{prop:gauss}
Let $F=e^{-x^2}$. As $\alpha\to\infty$ through the reals, the set of finite limit points of the
scaled zeros of $J^\alpha F$ is exactly $\{y:\Re y^2=0\}$, the two lines $y\in e^{\pm i\pi/4}\R$,
including $0$.
\end{proposition}

\begin{proof}
Put $z=-y^2$. Since $F(\alpha yu)=e^{\alpha^2zu^2}$ and $\alpha\int_0^1(1-u)^{\alpha-1}\,du=1$,
\eqref{eq:beta} gives $|Q_\alpha[F](y)|\le e^{\alpha^2\max(0,\Re z)}$. With $t=1-u$,
\[
Q_\alpha[F](y)=\alpha e^{\alpha^2z}\int_0^1t^{\alpha-1}e^{-\alpha^2zt(2-t)}\,dt.
\]

\emph{The side $\Re z<0$.} This is $\Omega_F$ (Proposition~\ref{prop:Omega}(3)), where $\LF$ is
zero-free, so by Theorem~\ref{thm:conv} compact subsets are eventually zero-free and
$\alpha^{-2}\log|Q_\alpha[F]|\to0$ there.

\emph{The side $\Re z>0$.} Let $K$ be a compact subset and fix a small $\delta>0$. Move the part
$0<t<\delta$ of the path to the ray $\arg t=-\arg z$. On the connecting arc $|t|=\delta$ and on
$[\delta,1]$ one has $\Re(zt(2-t))\ge c\delta$ for some $c>0$ uniform on $K$, so these parts
contribute at most $\alpha e^{\alpha^2\Re z}e^{-c\delta\alpha^2}$. On the ray put
$s=2\alpha^2zt$, so that $s$ is real and
\[
\int t^{\alpha-1}e^{-\alpha^2zt(2-t)}\,dt=(2\alpha^2z)^{-\alpha}\int_0^{2\alpha^2|z|\delta}
s^{\alpha-1}e^{-s}e^{s^2/(4\alpha^2z)}\,ds.
\]
This integral is $\Gamma(\alpha)$ times a $\mathrm{Gamma}(\alpha,1)$ average of $e^{s^2/(4\alpha^2z)}$,
truncated. For $s\le4\alpha$ the factor is bounded and tends to $e^{1/(4z)}$ in probability, since
$s/\alpha\to1$. For $s>4\alpha$ its modulus is at most $e^{s/4}$ once $\delta\le\frac12$, so that
part is $O(2^\alpha e^{-\alpha})$ relative to $\Gamma(\alpha)$. Hence
\[
Q_\alpha[F](y)=\frac{\alpha\Gamma(\alpha)e^{\alpha^2z}e^{1/(4z)}}{(2\alpha^2z)^\alpha}\,(1+o(1))
\]
uniformly on $K$, because $e^{-c\delta\alpha^2}$ is negligible against $(2\alpha^2|z|)^{-\alpha}
\Gamma(\alpha)$. So $K$ is eventually zero-free, and $\alpha^{-2}\log|Q_\alpha[F]|\to\Re z$ on $K$.

\emph{The lines.} Let $\Re y_0^2=0$ and suppose that a disk $B$ about $y_0$ contains no zeros of
$Q_{\alpha_j}[F]$ for some $\alpha_j\to\infty$. Then $v_j=\alpha_j^{-2}\log|Q_{\alpha_j}[F]|$ is
harmonic on $B$, $v_j\le u:=\max(0,-\Re y^2)$, and $v_j\to u$ off the two lines. As in Case~4 of
the proof of Theorem~\ref{thm:onexp}, Harnack's inequality gives a subsequence converging locally
uniformly to a harmonic function, which equals the continuous function $u$ on $B$. But $u\ge0$,
$u(y_0)=0$, and $u>0$ at points of $B$ where $\Re y^2<0$, which contradicts the minimum principle.
This argument applies also at $y_0=0$, although $Q_\alpha[F](0)=1$.
\end{proof}

A numerical check of the asymptotic formula, in the scaled form used in the proof, gives ratios
$1.0089$, $1.0022$, $1.0005$, $1.0001$ at $\alpha=80,320,1280,5120$ for $z=0.64$.

\section{One exponential plus a constant}\label{sec:oneexp}

Let $F=b_0+b_1e^{\mu x}$ with $b_1,\mu\ne0$, and put $\beta=b_0/b_1$. Then
$Q_\alpha[F](y)=b_1(\Phi_\alpha(\mu y)+\beta)$, where
\begin{equation}\label{eq:Phi}
\Phi_\alpha(w)=Q_\alpha[e^x](w)=\alpha\int_0^1t^{\alpha-1}e^{\alpha w(1-t)}\,dt,
\end{equation}
by \eqref{eq:beta} with $u=1-t$. So it suffices to work in the variable $w=\mu y$ with
$\Phi_\alpha+\beta$. With $\phi$ as before and $G(w)=we^{1-w}$, so that $\Re\phi=-\log|G|$, put
\[
H=\{\Re w>1\},\quad D_+=\{w\in H:\Re\phi(w)>0\},\quad\Sigma_+=\{w\in H:\Re\phi(w)=0\}.
\]
This $\Sigma_+$ agrees with Section~\ref{sec:szego}, since for $\Re\phi(w)=0$ the conditions
$\Re w>1$ and $|w|>1$ are equivalent. In the notation of Section~\ref{sec:szego},
$\{M_F>0\}=D_+$ and $\Gamma_F=\overline{\Sigma}_+=\Sigma_+\cup\{1\}$, both in the $w$-variable. The
rational continuation of $\LF$ is $R_F=b_1\bigl(1/(1-w)+\beta\bigr)$. We define its zero
$w^*=1+1/\beta$ only when $\beta\ne0$; then $w^*\ne1$.

The asymptotics (Lemma~\ref{lem:uniform}) follow Szeg\H{o}'s method \cite{Szego}: exact integral
representations along the segment $[0,w]$ and the ray $[w,\infty w)$, compared with the level sets
of $|G|$. The comparison function is $te^{1-t}$, which is $G$ on the real axis. The passage from
these asymptotics to the limit set (Case~4 of Theorem~\ref{thm:onexp}) is the
Beraha--Kahane--Weiss argument, in the form given by Sokal \cite[Theorem~1.5]{SokalChromatic}. We
apply it with an error term, a subexponential prefactor $\kappa_\alpha$, and real $\alpha$.

For $\Re w>0$ let
\begin{equation}\label{eq:Ealpha}
E_\alpha(w)=\Gamma(\alpha+1)(\alpha w)^{-\alpha}e^{\alpha w}=\kappa_\alpha e^{\alpha\phi(w)},
\qquad|E_\alpha(w)|=\kappa_\alpha e^{\alpha\Re\phi(w)},
\end{equation}
with principal powers, where $\kappa_\alpha=\Gamma(\alpha+1)e^\alpha\alpha^{-\alpha}
=\sqrt{2\pi\alpha}\,(1+O(1/\alpha))$.

\begin{lemma}\label{lem:Phi}
The function $\Phi_\alpha$ satisfies $w\Phi_\alpha'=\alpha\bigl((w-1)\Phi_\alpha+1\bigr)$. The formal
solution $\sum_{k\ge0}g_k(w)\alpha^{-k}$ is unique, with
\[
g_0=\frac1{1-w},\qquad g_k=\frac{w\,g_{k-1}'}{w-1}\quad(k\ge1),
\]
so $g_1=-w/(1-w)^3$ and $g_2=w(1+2w)/(1-w)^5$. Each $g_k$ is rational, its only pole is at $w=1$,
and $g_k'=O(|w|^{-2})$ at infinity. Moreover $g_k=p_k(\theta)g_0$, so $\sum_kg_k\alpha^{-k}$ is the
series of Theorem~\ref{thm:branch} for $F=e^x$.
\end{lemma}

\begin{proof}
Differentiate \eqref{eq:Phi} and use
$\alpha\int_0^1t^{\alpha-1}e^{\alpha w(1-t)}\,dt-\alpha w\int_0^1t^\alpha e^{\alpha w(1-t)}\,dt
=\bigl[t^\alpha e^{\alpha w(1-t)}\bigr]_0^1=1$. Substituting the formal series and comparing powers
of $\alpha$ gives the recursion, which determines each $g_k$. The pole and decay statements follow
by induction. For the last statement, write $g_k=\sum_ja_{k,j}w^j$ on $|w|<1$. The recursion
$(w-1)g_k=wg_{k-1}'$ says $a_{k,j}=a_{k,j-1}-j\,a_{k-1,j}$, with $a_{0,j}=1$ and $a_{k,0}=0$ for
$k\ge1$. Comparing coefficients of $h^k$ in $(1+jh)c_j(h)=c_{j-1}(h)$ gives the same recursion for
$p_k(j)$, with $p_0=1$ and $p_k(0)=0$ for $k\ge1$. Hence $a_{k,j}=p_k(j)$, that is,
$g_k=\sum_jp_k(j)w^j=p_k(\theta)g_0$ on $|w|<1$, and everywhere by analytic continuation.
\end{proof}

\begin{lemma}[Uniform expansions]\label{lem:uniform}
Let $S_N=\sum_{k=0}^Ng_k\alpha^{-k}$ and $f(t)=t^\alpha e^{\alpha w(1-t)}$ for $t>0$. For every
$N\ge0$ and $\alpha>0$:
\begin{enumerate}
\item for $w\in\C\setminus[1,\infty)$,
\[
\Phi_\alpha(w)-S_N(w)=-\alpha^{-N}w\int_0^1f(t)\,g_N'(tw)\,dt;
\]
\item for $\Re w>0$ with $w\notin(0,1]$,
\[
\Phi_\alpha(w)-E_\alpha(w)-S_N(w)=\alpha^{-N}w\int_1^\infty f(t)\,g_N'(tw)\,dt.
\]
\end{enumerate}
Consequently, uniformly for $w$ in a compact set $K\subset\{\Re w\le1\}\setminus\{1\}$,
\begin{equation}\tag{A}\label{eq:A}
\Phi_\alpha(w)=S_N(w)+O(\alpha^{-N-1}),
\end{equation}
and uniformly for $w$ in a compact set $K\subset\{\Re w\ge1\}\setminus\{1\}$,
\begin{equation}\tag{B}\label{eq:B}
\Phi_\alpha(w)=E_\alpha(w)+S_N(w)+O(\alpha^{-N-1}).
\end{equation}
\end{lemma}

\begin{proof}
Since $f'(t)=\alpha f(t)(1-wt)/t$, we have $\alpha t^{\alpha-1}e^{\alpha w(1-t)}=f'(t)/(1-wt)$. For
$w\notin[1,\infty)$, $1-wt\ne0$ on $[0,1]$, and one integration by parts gives (1) for $N=0$:
$\Phi_\alpha=[f/(1-wt)]_0^1-w\int_0^1f(1-wt)^{-2}\,dt$, with $f(0)=0$, $f(1)=1$ and
$g_0'(s)=(1-s)^{-2}$. For the inductive step, write $f=tf'/(\alpha(1-wt))$ and note that
$wt\,g_N'(tw)/(1-wt)=-g_{N+1}(tw)$ by the recursion. Then
\[
\begin{split}
w\int_0^1f\,g_N'(tw)\,dt&=-\frac1\alpha\int_0^1f'(t)g_{N+1}(tw)\,dt\\
&=-\frac1\alpha\Bigl(g_{N+1}(w)-w\int_0^1f\,g_{N+1}'(tw)\,dt\Bigr),
\end{split}
\]
which turns (1) at $N$ into (1) at $N+1$.

For (2), when $\Re w>0$, $\alpha\int_0^\infty t^{\alpha-1}e^{-\alpha wt}\,dt=\Gamma(\alpha+1)
(\alpha w)^{-\alpha}$ (principal power), so $\Phi_\alpha=E_\alpha-R_\alpha$ with
$R_\alpha=\alpha\int_1^\infty t^{\alpha-1}e^{\alpha w(1-t)}\,dt$. The same integrations by parts
apply on $[1,\infty)$, where $1-wt\ne0$ since $w\notin(0,1]$. The boundary terms at $\infty$ vanish
because $|f(t)|=t^\alpha e^{-\alpha(\Re w)(t-1)}\to0$. They give
$-R_\alpha-S_N=\alpha^{-N}w\int_1^\infty f\,g_N'(tw)\,dt$.

For the bounds, $|f(t)|=(te^{x(1-t)})^\alpha$ with $x=\Re w$. If $x\le1$ and $t\in[0,1]$, or $x\ge1$
and $t\ge1$, then $|f(t)|\le(te^{1-t})^\alpha$. Since $\log(1-u)+u\le-u^2/2$ for $u\in[0,1)$, and
$\log(1+u)-u\le-u^2/6$ on $[0,1]$ and $\le-u/4$ for $u\ge1$,
\[
\int_0^1(te^{1-t})^\alpha\,dt\le\sqrt{\frac\pi{2\alpha}},\qquad
\int_1^\infty(te^{1-t})^\alpha\,dt\le\sqrt{\frac{3\pi}{2\alpha}}+\frac4\alpha e^{-\alpha/4}.
\]
On $[0,1]\times K$ in case \eqref{eq:A}, and on $[1,\infty)\times K$ in case \eqref{eq:B}, $tw\ne1$,
and $g_N'(tw)\to0$ as $t\to\infty$. So $|wg_N'(tw)|\le C_{N,K}$, and the remainders in (1) and (2)
are $O(\alpha^{-N-1/2})$ uniformly on $K$. Applying this with $N+1$ in place of $N$, and using that
$g_{N+1}$ is bounded on $K$, improves the bound to $O(\alpha^{-N-1})$.
\end{proof}

On the line $\Re w=1$, \eqref{eq:A} and \eqref{eq:B} are consistent, because there
$|E_\alpha(w)|=\kappa_\alpha|w|^{-\alpha}\to0$ exponentially for $w\ne1$.

\begin{theorem}\label{thm:onexp}
Let $F=b_0+b_1e^{\mu x}$ with $b_1,\mu\ne0$ and $\beta=b_0/b_1$. In the variable $w=\mu y$, let
\[
\mathcal L=\bigl(\overline\Sigma_+\cup\{w^*\}\bigr)\setminus D_+,
\]
where $\{w^*\}$ is omitted if $\beta=0$. As $\alpha\to\infty$ through the reals:
\begin{enumerate}
\item for every $w_0\in\mathcal L$ and $r>0$, $\Phi_\alpha+\beta$ has a zero in $|w-w_0|<r$ for all
sufficiently large $\alpha$;
\item every $w_0\notin\mathcal L$ has a neighborhood that contains no zero of $\Phi_\alpha+\beta$ for
all sufficiently large $\alpha$;
\item if $w^*\notin D_+\cup\Sigma_+$, that is, if $\Re w^*\le1$ or $\Re\phi(w^*)<0$, then for large
$\alpha$ there is exactly one zero near $w^*$. This zero has the asymptotic expansion of
Theorem~\ref{thm:branch}, with $\LF$ replaced by $R_F$. In particular the corresponding zero of
$J^\alpha F$ is $r(\alpha)=\alpha w^*/\mu-(1+\beta)/\mu+O(1/\alpha)$.
\end{enumerate}
By (1) and (2), the sets of finite limit points of the zeros along every sequence $\alpha_k\to\infty$
coincide and equal $\mathcal L$, so the limit set of the scaled zeros of $J^\alpha F$ is
$\mu^{-1}\mathcal L$, and Theorem~\ref{thm:limitset} holds for $F$. The point $\infty$ is also a
limit point, since $\Sigma_+$ is unbounded.
\end{theorem}

\begin{proof}
Write $\ell(w)=1/(1-w)+\beta$ and $m=-\ell$. Every $w_0\in\C$ falls under one of the following cases.

\emph{Case 1: $\Re w_0\le1$, $w_0\ne1$.} Take a closed disk $B$ about $w_0$ avoiding $1$, inside
$\{\Re w<1\}$ if $\Re w_0<1$. If $\Re w_0=1$, then $|G(w_0)|=|w_0|>1$, so on the part of $B$ in
$\Re w\ge1$ we have $\Re\phi\le-\eta<0$ once $B$ is small. By \eqref{eq:A} and \eqref{eq:B} with
$N=0$, $\Phi_\alpha+\beta\to\ell$ uniformly on $B$. If $\ell(w_0)\ne0$, Hurwitz's theorem gives
(2). If $w_0=w^*$, Hurwitz's theorem gives exactly one zero near $w^*$, since $\ell$ has a simple zero there.

\emph{Case 2: $w_0\in H$, $\Re\phi(w_0)<0$.} On a small closed disk $B\subset H$ with
$\Re\phi\le-\eta$, \eqref{eq:B} gives $\Phi_\alpha+\beta=\ell+O(\alpha^{-1})+O(\sqrt\alpha\,
e^{-\alpha\eta})$, and Hurwitz's theorem applies as in Case~1.

\emph{Case 3: $w_0\in D_+$.} On a small closed disk $B\subset D_+$ with $\Re\phi\ge\eta>0$,
\eqref{eq:B} gives $|\Phi_\alpha+\beta|\ge\kappa_\alpha e^{\alpha\eta}-\max_B|\ell|-O(\alpha^{-1})>0$
for large $\alpha$. So $B$ is zero-free, even if $w^*\in B$.

\emph{Case 4: $w_0\in\Sigma_+$, $w_0\ne w^*$.} Take a disk $B=\{|w-w_0|<\rho\}$ with
$\overline B\subset H\setminus\{1\}$ and $m\ne0$ on $\overline B$. By \eqref{eq:B},
$\Phi_\alpha+\beta=E_\alpha-m+\varepsilon_\alpha$ with $\sup_B|\varepsilon_\alpha|\to0$. Suppose
that for some $\alpha_k\to\infty$, $\Phi_{\alpha_k}+\beta$ has no zero in $B$. Then
$v_k=\alpha_k^{-1}\log|\Phi_{\alpha_k}+\beta|$ is harmonic in $B$. Moreover
$v_k\le\max(\Re\phi,0)+o(1)$ uniformly, and $v_k$ converges pointwise to $u=\max(\Re\phi,0)$ off
$\Sigma_+$: where $\Re\phi>0$ the term $E_\alpha$ dominates, and where $\Re\phi<0$,
$|\Phi_\alpha+\beta|\to|m|\in(0,\infty)$. Since $\phi'(w_0)=1-1/w_0\ne0$, $B$ contains a point $w_1$
with $\Re\phi(w_1)<0$, where $v_k(w_1)\to0$. Let $M=\sup_k\sup_Bv_k<\infty$. Harnack's inequality
for the nonnegative harmonic functions $M-v_k$ on $B$, together with the boundedness of
$M-v_k(w_1)$, shows that the $v_k$ are locally uniformly bounded. A subsequence therefore converges
locally uniformly to a harmonic $v$, and $v=u$ on the dense set $B\setminus\Sigma_+$, hence on $B$.
But $u$ is not harmonic: $u(w_0)=0$, while $u$ is positive on an arc of every small circle about
$w_0$ and nonnegative elsewhere, so its mean over the circle is positive. This contradiction
proves (1) at $w_0$.

\emph{Closure.} The set of $w_0$ satisfying (1) is closed, and $\Sigma_+$ minus at most one point
is dense in $\overline\Sigma_+$. So (1) holds on $\overline\Sigma_+$, including $w=1$, and $w^*$ if
$w^*\in\Sigma_+$. Cases 1--4 then give (1) and (2) for every $w_0$; the only point on the line
$\Re w=1$ not covered by Case~1 is $w=1\in\overline\Sigma_+$.

\emph{Branch.} If $w^*\notin D_+\cup\Sigma_+$, then $w^*$ falls under Case~1 or Case~2. On a small
disk about $w^*$, \eqref{eq:A} and \eqref{eq:B} give $\Phi_\alpha+\beta=\beta+S_N+O(\alpha^{-N-1})$
for every $N$, the term $E_\alpha$ being exponentially small there. The zero therefore has the
formal expansion determined by $\beta+\sum g_k\alpha^{-k}$, exactly as in the proof of
Theorem~\ref{thm:branch}, and by Lemma~\ref{lem:Phi} this is the series of that theorem. Its first
coefficient is $C=w^*+w^{*2}\ell''(w^*)/(2\ell'(w^*))=w^*/(1-w^*)=-(1+\beta)$, since
$1-w^*=-1/\beta$. Returning to $y=w/\mu$ gives the formula for $r(\alpha)$.
\end{proof}

\begin{corollary}[Balance law]\label{cor:balance}
Let $K\subset H\setminus\{w^*\}$ be compact, and put $m(w)=1/(w-1)-\beta$. Every zero $w\in K$ of
$\Phi_\alpha+\beta$ satisfies
\[
\alpha\Re\phi(w)=\log|m(w)|-\log\kappa_\alpha+O(\alpha^{-1})
=-\log\frac{\sqrt{2\pi\alpha}}{|m(w)|}+O(\alpha^{-1}).
\]
Hence these zeros lie within $O(\log\alpha/\alpha)$ of $\Sigma_+$, uniformly on $K$. For $\beta=0$
this law is the balance of Remark~\ref{rem:balance}.
\end{corollary}

\begin{proof}
At a zero, \eqref{eq:B} gives $E_\alpha=m+O(\alpha^{-1})$ with $|m|\ge c_K>0$. So
$\log|E_\alpha|=\log|m|+O(\alpha^{-1})$, and $\log|E_\alpha|=\log\kappa_\alpha+\alpha\Re\phi$ by
\eqref{eq:Ealpha}. Since $\phi'\ne0$ on $K$, $|\Re\phi(w)|$ is comparable to the distance from $w$ to
$\Sigma_+$ on $K$.
\end{proof}

\begin{remark}\label{rem:fates}
Theorem~\ref{thm:onexp} gives four possible fates for the zero $w^*$ of the rational continuation
$R_F$. If $w^*\in\Omega_F$, the point $w^*$ is the limit of a branch (Theorem~\ref{thm:branch}; for $e^x-2$,
$C=-(1+\beta)=1$). If $w^*\in U_F\setminus\Omega_F$, the point is still the limit of a branch with the
same expansion (Example~\ref{ex:beyond}). If $w^*\in\Sigma_+$, the point is a limit point, as part of
$\Gamma_F$, but Theorem~\ref{thm:onexp}(3) does not describe the zeros near it. If $w^*\in D_+$, the point
attracts no zeros at all. For $F=e^x+\frac12$, the zero $w^*=3$ lies in $D_+$, since
$|G(3)|=3e^{-2}<1$. Numerically, $\Phi_\alpha+\frac12$ has no zeros in $[2.5,3.5]\times[-0.5,0.5]$
for $\alpha=20$, $40$, and $80.5$, and $|\Phi_\alpha(3)+\frac12|/|E_\alpha(3)|=1.000000$ to six digits. So
whether a zero of $R_F$ outside $\Omega_F$ is realized depends on dominance, not on the zero
itself. For $\beta=0$, Theorem~\ref{thm:onexp} reproves Szeg\H{o}'s theorem for the remainders
(Theorem~\ref{thm:szego}) by Szeg\H{o}'s method, for all real orders (compare \cite{Temme}).
\end{remark}

\section{The general exponential sum}\label{sec:general}

We now prove Theorem~\ref{thm:limitset} in general. The structure of the argument is that of
Beraha, Kahane, and Weiss in Sokal's form \cite[Theorem~1.5]{SokalChromatic}: the zeros accumulate
where two dominant terms tie, and at zeros of the coefficient of a uniquely dominant term. Sokal's
theorem does not apply verbatim. Our terms are not of the form $\alpha_k(y)\beta_k(y)^n$: the
parameter $\alpha$ is real, and the terms carry the prefactor $\kappa_\alpha$ and $O(1/\alpha)$ errors.
Moreover, the exponential terms switch on only in half-planes (the Stokes phenomenon of
Lemma~\ref{lem:uniform}), and Lemma~\ref{lem:uniform} fails at the corner points $1/\mu_k$. So we give
the argument in full. Sokal's
``no degenerate dominance'' hypothesis corresponds here to the functions $u_k$ and $u_k-u_l$ below
being nonconstant; this nonconstancy holds because the $\mu_k$ are distinct, and step (iv) uses it.

Let $F=\sum_kb_ke^{\mu_kx}$ with distinct $\mu_k$, all $b_k\ne0$, and at least one $\mu_k\ne0$.
Then $Q_\alpha[F](y)=\sum_kb_k\Phi_\alpha(\mu_ky)$, with $\Phi_\alpha(0)=1$ for a constant term. Let
\[
R_F(y)=\sum_k\frac{b_k}{1-\mu_ky},\qquad P=\{1/\mu_k:\mu_k\ne0\},
\]
so $R_F$ is a rational function, not identically zero, with simple poles exactly at $P$. For
$\mu_k\ne0$ put $u_k(y)=\Re\phi(\mu_ky)$, which is harmonic on $\C\setminus\{0\}$. Let
$A_k=\{\Re(\mu_ky)>1\}$ be the active half-plane of Section~\ref{sec:szego}, with closure
$\overline A_k$. Let
\[
M(y)=\max\bigl(\{0\}\cup\{u_k(y):y\in\overline A_k\}\bigr).
\]
On the line $\Re(\mu_ky)=1$ we have $u_k=-\log|\mu_ky|\le0$, with equality only at $1/\mu_k$. So
$M=M_F$ of Section~\ref{sec:szego}, and $M$ is continuous. The \emph{dominant set} $\dd(y)$
consists of the symbol $*$ (standing for $R_F$) if $M(y)=0$, together with every $k$ such that
$y\in\overline A_k$ and $u_k(y)=M(y)$. The dominant set is never empty.

\begin{lemma}[Global bound]\label{lem:global}
For $\alpha\ge1$ and all $w\in\C$, $|\Phi_\alpha(w)|\le(\kappa_\alpha+7\alpha)e^{\alpha M_1(w)}$,
where $M_1(w)=\max(0,\Re\phi(w))$ if $\Re w\ge1$ and $M_1(w)=0$ otherwise. Consequently
$|Q_\alpha[F](y)|\le\sum_k|b_k|(\kappa_\alpha+7\alpha)e^{\alpha M(y)}$ for all $y$.
\end{lemma}

\begin{proof}
By \eqref{eq:Phi}, $|\Phi_\alpha(w)|\le\Phi_\alpha(x)$ with $x=\Re w$, and $\Phi_\alpha(x)$
increases with $x$. If $x\le1$, then $\Phi_\alpha(x)\le\Phi_\alpha(1)\le e\alpha$, because
$t^{\alpha-1}e^{\alpha(1-t)}=(te^{1-t})^{\alpha-1}e^{1-t}\le e$ on $[0,1]$. If $x>1$, then
$\Phi_\alpha=E_\alpha-R_\alpha$ (proof of Lemma~\ref{lem:uniform}), with
$|E_\alpha(w)|=\kappa_\alpha e^{\alpha\Re\phi(w)}$. Moreover
$|R_\alpha(w)|\le\alpha\int_1^\infty t^{\alpha-1}e^{-\alpha(t-1)}\,dt\le\alpha\int_1^\infty
(te^{1-t})^\alpha\,dt\le\sqrt{3\pi\alpha/2}+4\le7\alpha$, by the bound in that proof. The second
statement follows because $M_1(\mu_ky)\le M(y)$ for every $k$.
\end{proof}

\begin{theorem}\label{thm:general}
With $F$ as above, let
\[
\mathcal L_F=\{y:|\dd(y)|\ge2\}\cup\{y:\dd(y)=\{*\},\ R_F(y)=0\}.
\]
As $\alpha\to\infty$ through the reals:
\begin{enumerate}
\item for every $y_0\in\mathcal L_F$ and $r>0$, $Q_\alpha[F]$ has a zero in $|y-y_0|<r$ for all
sufficiently large $\alpha$;
\item every $y_0\notin\mathcal L_F$ has a neighborhood free of zeros of $Q_\alpha[F]$ for all
sufficiently large $\alpha$.
\end{enumerate}
So $\mathcal L_F$ is exactly the set of finite limit points of the scaled zeros of $J^\alpha F$,
along every sequence $\alpha_k\to\infty$.
\end{theorem}

\begin{proof}
Every $y_0$ falls under exactly one of three cases.

\emph{Case I: $\dd(y_0)=\{*\}$.} Then $y_0\notin P$: at $1/\mu_k$ we have $u_k=0$, so
$\dd(1/\mu_k)\ni k$ whenever $M(1/\mu_k)=0$. Every $k$ with $y_0\in\overline A_k$ has
$u_k(y_0)<0$, and the $k$ with $\Re(\mu_ky_0)<1$ stay inactive nearby. So on a small closed disk
$B$ with $B\cap P=\emptyset$, every active $k$ has $u_k\le-\eta<0$. Lemma~\ref{lem:uniform}, applied
term by term on the compact sets $B\cap\{\Re(\mu_ky)\le1\}$ and $B\cap\{\Re(\mu_ky)\ge1\}$, gives
$Q_\alpha[F]=R_F+O(1/\alpha)+O(\sqrt\alpha\,e^{-\alpha\eta})$ uniformly on $B$. By Hurwitz's
theorem, zeros approach $y_0$ if and only if $R_F(y_0)=0$.

\emph{Case II: $\dd(y_0)=\{k\}$ for a single $k\ne*$.} Then $u_k(y_0)=M(y_0)=:M_0>0$, so
$\Re(\mu_ky_0)>1$ and $y_0\ne1/\mu_k$. Choose a small closed disk $B$ on which $\Re(\mu_ky)>1$,
$u_k\ge M_0-\eta$, and $M_1(\mu_ly)\le M_0-3\eta$ for every $l\ne k$; the last holds by continuity,
since each $l\ne k$ is either non-dominant at $y_0$ or inactive near $y_0$. By
Lemma~\ref{lem:uniform}\eqref{eq:B}, $|b_k\Phi_\alpha(\mu_ky)|\ge|b_k|\kappa_\alpha
e^{\alpha(M_0-\eta)}-K_1$. By Lemma~\ref{lem:global}, the remaining terms total at most
$K_2(\kappa_\alpha+7\alpha)e^{\alpha(M_0-3\eta)}$. So $Q_\alpha[F]\ne0$ on $B$ for large $\alpha$.

\emph{Case III: $|\dd(y_0)|\ge2$.} Suppose that for some $r>0$ and some $\alpha_j\to\infty$,
$Q_{\alpha_j}[F]$ has no zero in $B=\{|y-y_0|<r\}$, and put $v_j=\alpha_j^{-1}\log|Q_{\alpha_j}[F]|$,
which is harmonic on $B$. The proof has four steps.

(i) \emph{Upper bound.} By Lemma~\ref{lem:global}, $v_j\le M+O(\log\alpha_j/\alpha_j)$ uniformly on
$B$.

(ii) \emph{Pointwise limit.} Let $B'$ be the set of $y\in B$ that are not in $P$, not zeros of $R_F$,
not on any line $\Re(\mu_ky)=1$, and at which $|\dd(y)|=1$. Its complement in $B$ is contained in a
finite union of lines, points, and zero sets of the nonconstant harmonic functions $u_k$ and
$u_k-u_l$ (note $u_k-u_l=\Re((\mu_k-\mu_l)y)-\log|\mu_k/\mu_l|$). So $B'$ is dense. On $B'$,
$v_j\to M$ pointwise: if $\dd(y)=\{*\}$, Case~I gives $Q\to R_F(y)\ne0$, and if $\dd(y)=\{k\}$, the
estimates of Case~II give $|Q|=|b_k|\kappa_\alpha e^{\alpha u_k(y)}(1+o(1))$.

(iii) \emph{Harmonic limit.} Fix $y_1\in B'$ and let $M^*=\sup_j\sup_Bv_j<\infty$. Harnack's
inequality for $M^*-v_j\ge0$, with $v_j(y_1)$ convergent, shows that the $v_j$ are locally uniformly
bounded. A subsequence converges locally uniformly to a harmonic $v$ on $B$, and $v=M$ on the dense
set $B'$. Since $M$ is continuous, $v=M$ on $B$, so $M$ is harmonic on $B$.

(iv) \emph{Contradiction.} Suppose first that no $k\in\dd(y_0)$ has $y_0=1/\mu_k$. Then every
$k\in\dd(y_0)$ has $u_k(y_0)=M(y_0)\ge0$ and $y_0\ne1/\mu_k$, hence $\Re(\mu_ky_0)>1$, and every
index outside $\dd(y_0)$ is strictly smaller near $y_0$. So near $y_0$, $M=\max_{i\in\dd(y_0)}f_i$,
where $f_*=0$ and $f_k=u_k$ are harmonic. If $M$ were harmonic, each $M-f_i\ge0$ would be harmonic
and vanish at the interior point $y_0$, hence vanish identically. That vanishing would force $f_i\equiv f_j$
for two distinct $i,j\in\dd(y_0)$, which is impossible because $u_k$ and $u_k-u_l$ are nonconstant.
Suppose instead that $y_0=1/\mu_k$ with $k\in\dd(y_0)$. Then $M(y_0)=u_k(y_0)=0$, and the harmonic
function $M\ge0$ vanishes at $y_0$, so $M\equiv0$ near $y_0$. But at the points $y$ with
$\mu_ky=1+t$, $t>0$ small, we have $\Re(\mu_ky)>1$ and $u_k(y)=t-\log(1+t)>0$, so $M\ge u_k>0$.
Either way $M$ is not harmonic near $y_0$. This contradiction proves (1).

Cases I--III cover every $y_0$, and give (1) on $\mathcal L_F$ and (2) off it.
\end{proof}

\begin{corollary}\label{cor:limitset}
$\mathcal L_F=\Gamma_F\cup\bigl(Z(R_F)\cap U_F\bigr)$, where $Z(R_F)$ is the zero set of $R_F$.
Hence the limit-set statement of Theorem~\ref{thm:limitset} holds for every exponential sum.
\end{corollary}

\begin{proof}
\emph{Step 1: $\{|\dd|\ge2\}$ is closed.} Along a convergent sequence some fixed pair of indices is
dominant infinitely often. The defining conditions are closed, because $M$ and the $u_k$ are
continuous and the $\overline A_k$ are closed.

\emph{Step 2: $\{|\dd|\ge2\}\subseteq\Gamma_F\cup P_0$, where $P_0=\{1/\mu_k:M(1/\mu_k)=0\}$.} Let
$|\dd(y)|\ge2$ with $y\notin P_0$. Then every dominant $k$ has $u_k(y)=M(y)\ge0$ and $y\ne1/\mu_k$,
so $k$ is active in the strict sense of Section~\ref{sec:szego}. Hence $y$ lies in the tie set.

\emph{Step 3: $P_0\subseteq\Gamma_F$.} Let $y_0=1/\mu_k$ with $M(y_0)=0$, and suppose
$y_0\notin\Gamma_F$. Choose a disk $N$ about $y_0$ that misses $\Gamma_F$ and the rest of $P$, and put
$N^*=N\setminus\{y_0\}$. At each $z\in N^*$ the maximum defining $M_F$ is attained by a unique index
$i(z)$, and $i$ is locally constant on $N^*$. Indeed, every competitor is strictly smaller near $z$,
because an index on its boundary line at $z$ has $u_j(z)<0\le M(z)$, since $z\ne1/\mu_j$. Since $N^*$ is
connected, $i$ is constant and $M=f_i$ on $N^*$, where $f_*=0$ and $f_j=u_j$. Each $f_i$ is harmonic
on $N$ and $M$ is continuous, so $M$ is harmonic on $N$. This contradicts the second case of step
(iv) in the proof of Theorem~\ref{thm:general}.

\emph{Step 4.} Steps 2 and 3 give $\{|\dd|\ge2\}\subseteq\Gamma_F$. Conversely,
$\Gamma_F\subseteq\{|\dd|\ge2\}$, because the tie set lies in $\{|\dd|\ge2\}$ and that set is closed
by Step~1. We must still show that $\dd(y)=\{*\}$ if and only if $y\in U_F$. If $\dd(y)=\{*\}$, then
every $u_k$ with $y\in\overline A_k$ is negative at $y$, so $M\equiv0$ near $y$ and $y\in U_F$.
Conversely, if $y\in U_F$, then $M\equiv0$ near $y$. An active $k$ with $u_k(y)=0$ would give
$u_k>0$ nearby: for $y\ne1/\mu_k$ because $u_k$ is nonconstant and harmonic, and for $y=1/\mu_k$
by the argument at the end of step (iv). Hence $\dd(y)=\{*\}$.
\end{proof}

\begin{theorem}[Branches beyond $\Omega_F$]\label{thm:beyond}
Let $y^*$ be a simple zero of $R_F$ in $U_F$. For large $\alpha$ there is exactly one zero of
$Q_\alpha[F]$ near $y^*$. This zero has the asymptotic expansion obtained by formally solving
$\sum_nh^n(p_n(\theta)R_F)(y)=0$, as in Theorem~\ref{thm:branch}. In particular
$C=y^*+y^{*2}R_F''(y^*)/(2R_F'(y^*))$.
\end{theorem}

\begin{proof}
Here $y^*\notin P$, because $R_F$ has poles there, and $\dd(y^*)=\{*\}$. On a small disk about
$y^*$ every active endpoint term is exponentially small, while the rational parts remain, and
Lemma~\ref{lem:uniform} gives, for every $N$,
$Q_\alpha[F]=\sum_kb_kS_N(\mu_ky)+O(\alpha^{-N-1})$. Since $\theta$ commutes with $y\mapsto\mu_ky$,
Lemma~\ref{lem:Phi} gives $\sum_kb_kg_n(\mu_ky)=p_n(\theta)R_F$. The rest is the argument of
Theorem~\ref{thm:onexp}(3).
\end{proof}

The zeros near a tie are described as follows. In part~(2), $\kappa_\alpha$ is as in
\eqref{eq:Ealpha}.

\begin{proposition}[Zeros near ties]\label{prop:ties}
\begin{enumerate}
\item Suppose $\dd(y_0)=\{k,l\}$ with $M(y_0)>0$, so that two exponentials tie. Fix a small disk $B$
about $y_0$ and a smaller concentric disk $B_1$. For large $\alpha$, each of the points
\[
y_m=\frac{\alpha\lambda_{kl}+\log(-b_l/b_k)+2\pi im}{\alpha(\mu_k-\mu_l)},\qquad m\in\Z,
\]
that lies in $B_1$ has exactly one zero of $Q_\alpha[F]$ within distance $O(e^{-c\alpha})$ of it,
and there are no other zeros in $B_1$, up to boundary effects at $\partial B_1$. Here $\lambda_{kl}$
is the constant value on $B$ of $\Log(\mu_ky)-\Log(\mu_ly)$, which equals $\log(\mu_k/\mu_l)$ up to
a multiple of $2\pi i$. The points $y_m$ lie on the line
$\Re((\mu_k-\mu_l)y)=\log|\mu_k/\mu_l|+\alpha^{-1}\log|b_l/b_k|$, equally spaced at distance
$2\pi/(\alpha|\mu_k-\mu_l|)$. In the unscaled variable $x=\alpha y$, the zeros of $J^\alpha F$ near
the tie are therefore spaced $2\pi/|\mu_k-\mu_l|$ apart to leading order, independently of
$\alpha$.
\item Suppose $\dd(y_0)=\{*,k\}$, $y_0\ne1/\mu_k$ and $R_F(y_0)\ne0$, so that an exponential ties
with the rational part. Put
\[
Z_\alpha(y)=\alpha\phi(\mu_ky)+\log\kappa_\alpha+\log\bigl(b_k/R_F(y)\bigr).
\]
There are disks $B_1\Subset B$ about $y_0$ and a constant $K$ such that, for large $\alpha$: for
every integer $m$ with $i\pi(2m+1)\in Z_\alpha(B_1)$, $Q_\alpha[F]$ has exactly one zero within
$K\alpha^{-2}$ of $Z_\alpha^{-1}(i\pi(2m+1))$; and every zero of $Q_\alpha[F]$ in $B_1$ is of this form
for some $m$ with $i\pi(2m+1)\in Z_\alpha(B)$. In particular, the zeros in $B_1$ satisfy
$\alpha u_k(y)=\log|R_F(y)/b_k|-\log\kappa_\alpha+O(1/\alpha)$ and lie within $O(\log\alpha/\alpha)$ of the curve
$\{u_k=0\}$. Consecutive zeros are $2\pi/(\alpha|\mu_k-1/y|)\,(1+O(1/\alpha))$ apart. If
$\gamma\subset B_1$ is a compact arc of the curve $\{u_k=0\}$ with endpoints $y_a,y_b$, oriented by
increasing phase $\Im Z_\alpha$, the number of
integers $m$ with $\pi(2m+1)$ between $\Im Z_\alpha(y_a)$ and $\Im Z_\alpha(y_b)$, which index the
zeros along $\gamma$, is
\[
\frac\alpha{2\pi}\int_\gamma\Bigl|\mu_k-\frac1y\Bigr|\,|dy|+O(1).
\]
\end{enumerate}
\end{proposition}

\begin{proof}
(1) On $B$, both $k$ and $l$ are strictly active. By Lemma~\ref{lem:uniform}\eqref{eq:B} and
Lemma~\ref{lem:global}, $Q_\alpha[F]=b_lE_\alpha(\mu_ly)(1+\rho+\varepsilon)$, where
$\rho=b_kE_\alpha(\mu_ky)/(b_lE_\alpha(\mu_ly))$ and $|\varepsilon|=O(e^{-c\alpha})$ for some $c>0$.
The two logarithms have the same derivative $1/y$, so their difference is constant on $B$, and
$\rho=-e^{\alpha(\mu_k-\mu_l)(y-y_m)}$ for every $m$. In the variable $z=\alpha(\mu_k-\mu_l)(y-y_m)$,
the function $1-e^z$ satisfies $|1-e^z|\ge c_0>0$ outside the disks $|z-2\pi im'|<\frac12$. By
Rouch\'e's theorem there is exactly one zero in each disk, at distance $O(|\varepsilon|)$ from its
center.

(2) Since $u_k(y_0)=0$ and $y_0\ne1/\mu_k$, $y_0$ lies in the open half-plane $A_k$. On a small disk
$B\subset A_k$, the endpoint term of every exponential other than $k$ is exponentially small, since
that exponential is inactive or has $u_l\le-\eta<0$; its rational part remains and is part of $R_F$. For the $k$th term, Lemma~\ref{lem:uniform}\eqref{eq:B} gives
$\Phi_\alpha=E_\alpha+g_0+O(\alpha^{-1})$. Since $E_\alpha(w)=\kappa_\alpha e^{\alpha\phi(w)}$ exactly and $R_F\ne0$ on $B$, we obtain
\[
Q_\alpha[F]=R_F\bigl(1+e^{Z_\alpha}+\varepsilon_\alpha\bigr),\qquad\varepsilon_\alpha=O(\alpha^{-1})
\ \text{uniformly on }B.
\]
Next, $Z_\alpha'(y)=\alpha(\mu_k-1/y)+O(1)$, because $\mu_k\phi'(\mu_ky)=\mu_k-1/y\ne0$. Shrink $B$
and choose $\psi$ so that $\Re(e^{i\psi}Z_\alpha')\ge c\alpha$ on $B$ for large $\alpha$. Integrating
along segments gives $|Z_\alpha(y)-Z_\alpha(y')|\ge c\alpha|y-y'|$ for $y,y'\in B$, so $Z_\alpha$ is
univalent on $B$, and $Z_\alpha(B_1)$ lies at distance at least $c\alpha\operatorname{dist}(B_1,\partial B)$
from the complement of $Z_\alpha(B)$. The function $1+e^z$ has simple zeros at $i\pi(2m+1)$, and
$|1+e^z|\ge c_0>0$ off the disks of radius $\frac12$ about them. Rouch\'e's theorem in the
$z$-plane gives exactly one zero of $1+e^z+\varepsilon_\alpha$ in each such disk inside $Z_\alpha(B)$,
at distance $O(\alpha^{-1})$ from $i\pi(2m+1)$, and no others. By the margin above, the disks
attached to points of $Z_\alpha(B_1)$ lie in $Z_\alpha(B)$, and every zero in $B_1$ lies in such a
disk, whose center $i\pi(2m+1)$ lies in $Z_\alpha(B)$ but possibly outside $Z_\alpha(B_1)$. Pulling back by
$Z_\alpha^{-1}$, whose derivative is $O(1/\alpha)$, gives the localization, the balance law (from
$\Re Z_\alpha=0$ to leading order), the spacing $2\pi/|Z_\alpha'|$, and the count, since along the curve
$d\,\Im Z_\alpha=|Z_\alpha'|\,|dy|$ to leading order.
\end{proof}

For $F=e^x$ the tie curve of part~(2) is $\Sigma_+$, and the spacing law predicts consecutive
scaled zeros of $J^ne^x$ at distance $2\pi/(n|1-1/w|)$. Numerically, for consecutive zeros near
$w=1.6+1.2i$ at $n=40$, $80$, and $160$, the observed spacings agree with this prediction to within
$0.2\%$, with the discrepancy decreasing in $n$.

\begin{example}\label{ex:twoexp}
Take $F=e^x+e^{ix}$. Both exponentials are active for $\Re y>1$ and $\Im y<-1$, and they tie on the
line $y=t(1-i)$. The common value of $u_1$ and $u_2$ there is $t-1-\log(\sqrt2\,t)$, which is
positive for $t>2.08$. At $\alpha=40$, Proposition~\ref{prop:ties}(1) predicts zeros at
$y=t_m(1-i)$, $t_m=\frac\pi2\bigl(\frac12-\frac{2m+1}\alpha\bigr)$, spaced
$2\pi/(40\sqrt2)=0.11107$ apart; those with $t_m\in[2.6,3.4]$ are the ten points
$-33\le m\le-24$. Numerically, Newton's method from these points converges to zeros within
$1.2\times10^{-9}$ of them, and an argument-principle count on the strip of half-width $0.3$ about
the line, between consecutive midpoints, gives $10.0000$, consistent with ten zeros there. This
numerical count is not certified. Near $3-1.5i$, where $e^x$ strictly dominates ($u_1=0.790$), no zeros are found.

For $F=\cos x+b$ with $b=-1/(1+y^{*2})$ and $y^*=1.5+1.3i$, the zero $y^*$ of $R_F$ lies outside
$\Omega_F=\{|\Im y|<1\}$, and the active exponential there has $u=-0.386<0$, so $y^*\in U_F$. The
zeros of $Q_\alpha[F]$ at $\alpha=40,80,160$ give, after Richardson extrapolation,
$\alpha(y_\alpha-y^*)\to0.0902-1.0833i$, while Theorem~\ref{thm:beyond} predicts
$C=0.0900-1.0832i$.
\end{example}

\section{Open problems}\label{sec:open}

\begin{enumerate}
\item Prove Conjecture~\ref{conj:largeorder}, for instance by uniform singularity analysis of the
coefficients of $Q$ near $\lambda$ combined with Lagrange inversion. Separately, compute the Stokes
constants of the zero branch and show that they do not vanish, so that the allowed singularities of
Theorem~\ref{thm:resurgent}, including the multiples $2\zeta,3\zeta,\dots$, actually occur. Remove the
hypothesis that $\Omega$ is discrete in Theorem~\ref{thm:resurgent}, perhaps with the discrete
filtered sets of \cite{KamimotoSauzin}; determine the Stokes jump of a zero branch across $\Sigma_S$;
and extend Theorem~\ref{thm:summable} beyond $U$.
\item Exponentially small effects near collisions. Two regimes follow from standard local
perturbation arguments. If an analytic family has an exactly tuned zero of multiplicity $q$ with
uniformly nonzero leading coefficient, a perturbation of size $h^\sigma e^{-A/h}$ that does not vanish
at the zero splits it on the scale $h^{\sigma/q}e^{-A/(qh)}$. After Hermite splitting
(Proposition~\ref{prop:hermite}), the derivative at each zero is of order $h^{(q-1)/2}$, so the same
perturbation moves each zero only by $O(h^{\sigma-(q-1)/2}e^{-A/h})$; perturbations comparable to
$h^{q/2}$ change the limiting profile $\He_q$ itself. A theory that is uniform in $q$, in nearby
external zeros, and in moving parameters, and the collision theory of \cite[\S10]{ARD} for entire
$F$, remain open.
\item Infinite exponential sums. For $F=\sum_kb_ke^{\mu_kx}$ with $\sum_k|b_k|<\infty$ and
$\sup_k|\mu_k|<\infty$, the kernel estimates give the Laplace limit and the finite-order expansions of
Section~\ref{sec:branch} on regions where $\sup_k\Re(\mu_ky)\le1-\delta$, so the local results
extend. Extend Theorems~\ref{thm:limitset} and~\ref{thm:general} and Proposition~\ref{prop:ties};
the dominance argument must then handle suprema that are not attained, as for
$F=\sum_{k\ge2}2^{-k}e^{(1-1/k)x}$. The tie criterion cannot be used unchanged, because the
representation is not unique. There are absolutely summable representations
$1=c+\sum_kb_ke^{\mu_kx}$ with $|\mu_k|<1$, all $b_k\ne0$, and exponents accumulating on the unit
circle. They are built from averages of $e^{r\omega x}$ over the roots of unity $\omega$ of each
order $n$, with radii $r_n\uparrow1$ and coefficients chosen to cancel every positive Taylor
coefficient at $0$. For real $y>1$ such a representation has active heights approaching
$y-1-\log y>0$, yet $Q_\alpha[1]=1$ has no zeros.
\item Describe the zeros for $F$ of order greater than $1$, where $0\notin\Omega_F$ and $\Omega_F$
may be a sector, a union of sectors, or empty (Proposition~\ref{prop:Omega}(3)). For $e^{-x^2}$,
Proposition~\ref{prop:gauss} gives the answer; the general case is open.
\item Theorem~\ref{thm:count} realizes every finite conjugation-symmetric configuration of nonzero
limiting zeros, and Remark~\ref{rem:parity} settles a prescribed order at the origin for
trigonometric polynomials and shows that, without a growth restriction, every locally finite
configuration occurs. Characterize the configurations that occur under fixed growth constraints,
such as exponential type below a given bound, including odd total counts outside the trigonometric
polynomials.
\end{enumerate}

\section*{Acknowledgments}
This research received no external funding.

\emph{Use of artificial intelligence.} This paper extends a preprint by the author \cite{ARD} from
polynomials to entire functions. The research idea and the questions studied are the author's: he
asked what becomes of the root dynamics of \cite{ARD} when higher-order terms are added to a
polynomial without end, and he asked for the corresponding laws of convergence, motion, multiple
zeros, and real zeros. The author directed the work, including the use and cross-review of the AI
systems below; reviewed the definitions, statements, and proofs; and takes responsibility for the
content, including any errors. No AI system is listed as an author. Classical results are
attributed in the text. Generative AI systems were used to develop proofs and computations, write
the Python code for the exact and numerical checks and the figure, and draft an early version of
the text, which the author reviewed, revised, and finalized. The systems used were the OpenAI model
GPT-6.3 Astra and the Anthropic models Claude Opus~5 and Claude Opus~5.5. Under the author's direction, these models proposed results and proofs; reviewed drafts
for errors, gaps, and overlaps with the literature; and carried out the computations described in
the examples, remarks, and tables. Their contributions were cross-checked between systems and
verified by the author, by exact or numerical computation where possible.

\emph{Code availability.} A Python~3 script that reproduces the main exact and numerical checks,
listed in its header, is provided as an ancillary file with the arXiv version of this paper.


\begin{thebibliography}{99}

\bibitem{ARD}
P.~Lawless, \emph{Asymptotic root dynamics under repeated and fractional integration},
arXiv:2610.12498v2 (2026), math.CV.

\bibitem{Balser}
W.~Balser, \emph{Formal power series and linear systems of meromorphic ordinary differential
equations}, Universitext, Springer-Verlag, New York, 2000.

\bibitem{BleherMallison}
P.~Bleher and R.~Mallison, Jr., \emph{Zeros of sections of exponential sums}, Int. Math. Res. Not.
(2006), Art. ID 38937, 49~pp., arXiv:math-ph/0605066.

\bibitem{Boas}
R.~P. Boas, Jr., \emph{Entire functions}, Academic Press, New York, 1954.

\bibitem{BCD}
P.~B. Borwein, W.~Chen, and K.~Dilcher, \emph{Zeros of iterated integrals of polynomials},
Canad. J. Math. \textbf{47} (1995), no.~1, 65--87, DOI 10.4153/CJM-1995-004-1. MR1319690

\bibitem{Corless}
R.~M. Corless, G.~H. Gonnet, D.~E.~G. Hare, D.~J. Jeffrey, and D.~E. Knuth, \emph{On the
Lambert $W$ function}, Adv. Comput. Math. \textbf{5} (1996), 329--359,
DOI 10.1007/BF02124750.

\bibitem{KamimotoSauzin}
S.~Kamimoto and D.~Sauzin, \emph{Iterated convolutions and endless Riemann surfaces}, Ann. Sc.
Norm. Super. Pisa Cl. Sci. (5) \textbf{20} (2020), no.~1, 177--215, arXiv:1610.05453.

\bibitem{NemesII}
G.~Nemes, \emph{The resurgence properties of the incomplete gamma function~II}, Stud. Appl.
Math. \textbf{135} (2015), no.~1, 86--116, DOI 10.1111/sapm.12077.

\bibitem{NemesI}
\bysame, \emph{The resurgence properties of the incomplete gamma function,~I}, Anal. Appl.
(Singap.) \textbf{14} (2016), no.~5, 631--677, DOI 10.1142/S0219530515500128.

\bibitem{Nemes}
\bysame, \emph{Resurgence in the transition region: the incomplete gamma function}, SIGMA
Symmetry Integrability Geom. Methods Appl. \textbf{20} (2024), Paper No.~026,
DOI 10.3842/SIGMA.2024.026.

\bibitem{NemesOD}
G.~Nemes and A.~B. Olde Daalhuis, \emph{Asymptotic expansions for the incomplete gamma function
in the transition regions}, Math. Comp. \textbf{88} (2019), no.~318, 1805--1827,
DOI 10.1090/mcom/3391.

\bibitem{NR}
D.~J. Newman and T.~J. Rivlin, \emph{The zeros of the partial sums of the exponential
function}, J. Approximation Theory \textbf{5} (1972), 405--412,
DOI 10.1016/0021-9045(72)90007-X. MR338328

\bibitem{NRcorr}
\bysame, \emph{Correction: ``The zeros of the partial sums of the exponential function''},
J. Approximation Theory \textbf{16} (1976), no.~4, 299--300.

\bibitem{Nikolaev}
N.~Nikolaev, \emph{Gevrey asymptotic implicit function theorem}, Enseign. Math. (2) \textbf{70}
(2024), no.~1-2, 251--282, DOI 10.4171/LEM/1061.

\bibitem{OldeDaalhuis}
A.~B. Olde Daalhuis, \emph{On the resurgence properties of the uniform asymptotic expansion of
the incomplete gamma function}, Methods Appl. Anal. \textbf{5} (1998), no.~4, 425--438, DOI 10.4310/MAA.1998.v5.n4.a7.

\bibitem{DLMF}
F.~W.~J. Olver et al. (eds.), \emph{NIST Digital Library of Mathematical Functions},
Release 1.2.8, \url{https://dlmf.nist.gov}, accessed November 2026.

\bibitem{PratherShaw}
C.~L. Prather and J.~K. Shaw, \emph{Zeros of successive iterates of multiplier-sequence
operators}, Pacific J. Math. \textbf{104} (1983), no.~1, 205--218, DOI 10.2140/pjm.1983.104.205.

\bibitem{Sauzin}
D.~Sauzin, \emph{Nonlinear analysis with resurgent functions}, Ann. Sci. \'Ec. Norm. Sup\'er.
(4) \textbf{48} (2015), no.~3, 667--702, DOI 10.24033/asens.2255. MR3377056

\bibitem{SokalWatson}
A.~D. Sokal, \emph{An improvement of Watson's theorem on Borel summability}, J. Math. Phys.
\textbf{21} (1980), no.~2, 261--263, DOI 10.1063/1.524408.

\bibitem{SokalChromatic}
\bysame, \emph{Chromatic roots are dense in the whole complex plane}, Combin. Probab. Comput.
\textbf{13} (2004), no.~2, 221--261, DOI 10.1017/S0963548303006023.

\bibitem{Szego}
G.~Szeg\H{o}, \emph{\"Uber eine Eigenschaft der Exponentialreihe}, Sitzungsber. Berl. Math.
Ges. \textbf{23} (1924), 50--64.

\bibitem{Temme}
N.~M. Temme, \emph{Asymptotics of zeros of incomplete gamma functions}, Ann. Numer. Math.
\textbf{2} (1995), 415--423.

\end{thebibliography}
\end{document}